\documentclass[11pt]{amsart}
\usepackage[T1]{fontenc}
\usepackage{lmodern}
\usepackage[margin=1.1in]{geometry}
\usepackage{amssymb,mathtools,microtype,booktabs,tikz}
\usepackage[colorlinks=true,linkcolor=blue!45!black,citecolor=blue!45!black,urlcolor=blue!45!black]{hyperref}
\hypersetup{
 pdftitle={On the Polynomiality of Characteristic Polynomials of q-Deformations},
 pdfauthor={Tongyu Nian}
}
\numberwithin{equation}{section}
\definecolor{triangleRed}{HTML}{B44245}
\definecolor{linkBlue}{HTML}{2468A0}
\tikzset{
 triangle edge/.style={draw=triangleRed,line width=1.05pt},
 connecting edge/.style={draw=linkBlue,line width=1.15pt,
   dash pattern=on 4pt off 2.5pt,preaction={draw=white,line width=3.5pt,solid}},
 graph vertex/.style={circle,draw=black!80,fill=white,line width=0.7pt,
   minimum size=6.5mm,inner sep=0pt,font=\small}
}

\newtheorem{theorem}{Theorem}[section]
\newtheorem{proposition}[theorem]{Proposition}
\newtheorem{lemma}[theorem]{Lemma}
\newtheorem{conjecture}[theorem]{Conjecture}
\newtheorem{corollary}[theorem]{Corollary}

\newcommand{\A}{\mathcal A}
\newcommand{\F}{\mathbb F}
\newcommand{\Q}{\mathbb Q}
\newcommand{\Z}{\mathbb Z}
\newcommand{\PP}{\mathbb P}
\newcommand{\Tri}{\mathcal T}
\newcommand{\D}{\mathcal D}
\newcommand{\ind}{\mathbf 1}
\DeclareMathOperator{\GL}{GL}
\DeclareMathOperator{\supp}{supp}
\DeclareMathOperator{\rank}{rank}
\newcommand{\C}{\mathbb C}
\newcommand{\gauss}[2]{\genfrac{[}{]}{0pt}{}{#1}{#2}_q}
\newcommand{\stirling}[2]{\genfrac{\{}{\}}{0pt}{}{#1}{#2}}

\title[Characteristic polynomials of $q$-deformations]{On the Polynomiality of Characteristic Polynomials of \texorpdfstring{$q$}{q}-Deformations}
\author{Tongyu Nian}
\address{Department of Mathematics, The University of Osaka, Toyonaka, Osaka 560-0043, Japan}
\email{u487971i@ecs.osaka-u.ac.jp}

\begin{document}
\begin{abstract}
Nian, Tsujie, Uchiumi, and Yoshinaga conjectured that the characteristic
polynomial of the $q$-deformation of a graphic arrangement is a polynomial
in both $q$ and $T$. We construct counterexamples on $13$ and $11$ vertices
from the Fano plane. For the nine-vertex graph $K_{3,3,3}$, polynomiality
would force a congruence between the normalized coloring counts at
two field orders. Every graph on at
most eight vertices satisfies polynomiality, so nine is the smallest
number of vertices in a counterexample. Using the M\"obius--Kantor configuration, we construct a
$14$-vertex graph for which polynomiality fails even when $q$ is restricted
to powers of two. Finally, whenever the bivariate polynomial exists, its
normalized limit as $q\to1$ is the chromatic polynomial.
\end{abstract}
\maketitle

\section{Introduction}\label{sec:introduction}

Let $G=([\ell],E)$ be a finite simple graph. The \emph{graphic arrangement} of $G$ is
\[
 \A_G=\{x_u-x_v=0:(u,v)\in E\}.
\]
It is well known that its characteristic polynomial $\chi(\A_G,T)$ coincides with the chromatic polynomial $\chi(G,T)$ \cite{OrlikTerao}. For a prime power $q$, Nian, Tsujie, Uchiumi, and Yoshinaga \cite{NianTsujieUchiumiYoshinaga} introduced the \emph{$q$-deformation} of $\A_G$ in $\F_q^\ell$ by
\[
 \A_G^q=\left\{\ker\left(\sum_{v\in[\ell]}a_vx_v\right):
 a\in\F_q^\ell\setminus\{0\},\ \supp(a)\text{ is a clique of }G\right\}.
\]
For chordal graphs and triangle-free graphs, they proved that $\chi(\A_G^q,T)$ is a polynomial in $q$ and $T$, from which the chromatic polynomial can be recovered by taking a normalized limit as $q\to1$ \cite[Theorems~16 and~23]{NianTsujieUchiumiYoshinaga}. They proposed the following conjecture for general graphs.

\begin{conjecture}[{\cite[Conjecture~13]{NianTsujieUchiumiYoshinaga}}]
\label{conj:ntuy}
For every finite simple graph $G=([\ell],E)$, the following hold.
\begin{enumerate}
 \item There is a polynomial $P_G(Q,T)\in\Q[Q,T]$ with
 $\chi(\A_G^q,T)=P_G(q,T)$ for every prime power $q$.
 \item For this polynomial,
 \begin{equation}\label{eq:conjlimit}
   \lim_{q\to1}\frac{P_G(q,q^t)}{(q-1)^\ell}=\chi(G,t).
 \end{equation}
\end{enumerate}
\end{conjecture}

We refer to part~(1) as \emph{polynomiality}. In Section~\ref{sec:fano} we
construct two counterexamples from the Fano plane, on $13$ and $11$ vertices.
The value at $T=q^3$ depends on the characteristic
of $\F_q$ in both cases. We obtain these graphs by splitting points of
the Fano plane. The construction needs at least $13$ vertices when the
generating triangles are the only triangles, and at least $11$ when
additional triangles are allowed and the graph is $K_4$-free.

In Section~\ref{sec:k333}, we prove that $K_{3,3,3}$ fails polynomiality
using a congruence for normalized projective vector coloring counts.
Section~\ref{sec:char2} uses the M\"obius--Kantor configuration to construct
a $14$-vertex graph for which the value at $T=q^3$ has different polynomial
expressions for $q=2^k$ according to the parity of $k$.

Section~\ref{sec:eight} proves polynomiality for all
graphs on at most eight vertices. Together with $K_{3,3,3}$, this determines
the minimum order of a counterexample. Section~\ref{sec:limit} proves
that part~(1) of Conjecture~\ref{conj:ntuy} implies part~(2).

\section{Vector colorings and incidence counts}\label{sec:incidence}

We first recall the interpretation of the characteristic polynomial in terms of vector colorings. A $k$-dimensional \emph{vector coloring} of $G$ over $\F_q$ is a map $c:[\ell]\to\F_q^k$ such that $(c(v))_{v\in K}$ is linearly independent for every clique $K$ of $G$. In particular, all $c(v)$ are nonzero. Projectivizing gives a \emph{projective vector coloring} $p:[\ell]\to\PP^{k-1}(\F_q)$. Here independence of projective points means linear independence of their nonzero representatives.

Let $N_G^{(k)}(q)$ be the number of projective vector colorings, and put $N_G(q)=N_G^{(3)}(q)$. In the proof of \cite[Theorem~14]{NianTsujieUchiumiYoshinaga}, $\chi(\A_G^q,q^k)$ counts vector colorings into $\F_q^k$. Each projective coloring has $(q-1)^\ell$ lifts, so
\begin{equation}\label{eq:ff}
 \chi(\A_G^q,q^k)=(q-1)^{\ell}N_G^{(k)}(q)
 \qquad (k\ge1).
\end{equation}

For a $K_4$-free graph, the only clique conditions in $\PP^2(\F_q)$ are that adjacent vertices have distinct images and that the three vertices of every triangle have noncollinear images. Thus $N_G(q)$ can be studied by inclusion--exclusion on collinear triangles. Write $\Tri(G)$ for the set of triangles of $G$.

Let $B=(L\sqcup R,E_B)$ be a finite simple bipartite graph. We call the vertices in $L$ \emph{point vertices} and those in $R$ \emph{line vertices}. Let $\mathcal L_q$ be the set of lines of $\PP^2(\F_q)$. The \emph{point--line incidence count} of $B$ is
\[
 H_B(q)=
 \#\left\{(p,\lambda)\;\middle|\;
 \begin{array}{l}
 p:L\to\PP^2(\F_q),\quad \lambda:R\to\mathcal L_q,\\
 p(u)\in\lambda(r)\text{ for every }(u,r)\in E_B
 \end{array}
 \right\}.
\]
The maps need not be injective, and nonedges impose no conditions. Write $B-v$ for vertex deletion and $B/(u=w)$ for identification of vertices in the same part, with parallel edges merged.

The following formulas reduce incidence counts to those of smaller graphs.
\begin{lemma}\label{lem:rec}
Let $v$ be a vertex of $B$. For degrees $0,1,2$, we have
\begin{align}
 \deg(v)=0:\qquad H_B(q)&=(q^2+q+1)H_{B-v}(q),\label{eq:deg0}\\
 \deg(v)=1:\qquad H_B(q)&=(q+1)H_{B-v}(q),\label{eq:deg1}\\
 N_B(v)=\{u,w\}:\qquad H_B(q)&=H_{B-v}(q)+qH_{(B-v)/(u=w)}(q).\label{eq:deg2}
\end{align}
If $u_1,u_2\in L$ and $r_1,r_2\in R$ form a $4$-cycle, then
\begin{equation}\label{eq:c4}
 H_B(q)=H_{B/(u_1=u_2)}(q)+H_{B/(r_1=r_2)}(q)
       -H_{B/(u_1=u_2,\,r_1=r_2)}(q).
\end{equation}
\end{lemma}
\begin{proof}
There are $q^2+q+1$ points and equally many lines in the plane, with $q+1$ points on each line and $q+1$ lines through each point. This gives \eqref{eq:deg0} and~\eqref{eq:deg1}.

For \eqref{eq:deg2}, suppose that $v$ is a line vertex with neighbors $u,w$. Once a pair $(p,\lambda)$ on $B-v$ is fixed, there is one choice for the line at $v$ if $p(u)\ne p(w)$, and $q+1$ choices if $p(u)=p(w)$. Thus every pair contributes once, and pairs with $p(u)=p(w)$ contribute an additional $q$ times. The latter pairs are counted by $H_{(B-v)/(u=w)}(q)$. The case of a point vertex follows by duality.

In a $4$-cycle, either the two point images coincide or the two line images coincide, since distinct points determine a unique line. Inclusion--exclusion gives \eqref{eq:c4}.
\end{proof}

For related reductions with distinct point images, see Glynn \cite{Glynn1988} and Kaplan et al.~\cite{Kaplan2017}. In our setting, allowing coincidences makes every reduction in Lemma~\ref{lem:rec} applicable without further restrictions.

Let $\mathcal D$ be a family of triples on a finite set $I$. A \emph{strong realization} of $\mathcal D$ over $\F_q$ is an injective map $p:I\to\PP^2(\F_q)$ such that, for every three-element subset $A\subseteq I$, the points of $p(A)$ are collinear if and only if $A\in\mathcal D$. This is the form of \cite[Definition~1.6]{Kaplan2017} for configurations whose lines containing at least three points are triples.

The Fano plane is the smallest superfiguration in the sense of Kaplan et al.~\cite[Definition~1.7]{Kaplan2017}. Let $F$ be the incidence graph of the Fano triple system
\begin{equation}\label{eq:fano}
 \D_F=\{abd,ace,bcf,afg,beg,cdg,def\}.
\end{equation}
Set
\[
 \Delta(q)=q^3(q^3-1)(q^2-1)\ind_{\operatorname{char}\F_q=2}.
\]
The term $\Delta(q)$ will account for the dependence on the characteristic.

\begin{lemma}\label{lem:small}
Let $B=(L\sqcup R,E_B)$ be a bipartite graph.
\begin{enumerate}
 \item If $\min(|L|,|R|)\le6$, then $H_B(q)$ is given by a polynomial in $\Z[Q]$.
 \item If $\min(|L|,|R|)\le7$, then $H_B(q)=U_B(q)+V_B(q)\Delta(q)$ for some $U_B,V_B\in\Z[Q]$.
\end{enumerate}
For $F$ itself, $H_F(q)=R_F(q)+\Delta(q)$ with $R_F\in\Z[Q]$.
\end{lemma}
\begin{proof}
Apply Lemma~\ref{lem:rec} repeatedly. Each step decreases the number of vertices and enlarges neither part. A nonempty graph to which no reduction applies has minimum degree at least three and no $4$-cycle. Choose a vertex $v$ and three of its neighbors. Each of these neighbors has at least two further neighbors, all distinct because there is no $4$-cycle. Hence the part containing $v$ has at least seven vertices. The same argument applies to the other part. If either part initially has at most six vertices, every branch of the reduction therefore ends at the empty graph, whose count is $1$. All coefficients in the reductions lie in $\Z[q]$, proving~(1).

For~(2), it remains to consider a graph to which no reduction applies and for which one part has exactly seven vertices. By duality, assume $|R|=7$. Since two vertices of $R$ have at most one common neighbor,
\[
 21\le 3|L|\le\sum_{u\in L}\binom{\deg(u)}2\le\binom72=21.
\]
Equality forces $|L|=7$, degree three at every vertex of $L$, and exactly one common neighbor for each pair in $R$. The vertices of $R$ also have degree three, since the graph has $21$ edges. Thus the neighborhoods of the line vertices form a Steiner triple system on seven points. This system is unique up to isomorphism \cite{Glynn1988,Kaplan2017}, so the remaining graph is $F$.

We now compute the part of $H_F(q)$ that is not polynomial. Separate the pairs $(p,\lambda)$ according to whether both maps are injective. The pairs for which at least one map is noninjective are counted by inclusion--exclusion on coincidences of point or line images. Each term identifies two vertices in one part, leaving at most six vertices in that part. By~(1), their total is a polynomial $R_F(q)$.

If both maps are injective, there can be no collinear triple outside $\D_F$. Indeed, two pairs in such a triple belong to distinct Fano triples, but their images would determine the same line. Thus $p$ is a strong realization of $\D_F$. Conversely, a strong realization determines a unique injective line map.

Glynn \cite[Theorem~4.5(i)]{Glynn1988} counts $\Delta(q)/168$ Fano subplanes in $\PP^2(\F_q)$. Each subplane gives $168$ strong realizations of $\D_F$, obtained by composing one isomorphism onto the subplane with the $168$ automorphisms of the Fano triple system. Hence the number of pairs with both maps injective is $\Delta(q)$.
Therefore $H_F(q)=R_F(q)+\Delta(q)$. Every reduction ends either at the empty graph or at $F$, with coefficients in $\Z[q]$. This proves~(2).
\end{proof}

The incidence reductions also count maps from small sets with given
collinearity conditions.

\begin{lemma}\label{lem:seven-collinear}
Let $I$ be a set with $|I|\le7$ and $\mathcal S$ a family of distinct
three-element subsets of $I$. Then
\[
 Z_{\mathcal S}(q)=\#\{p:I\to\PP^2(\F_q)\mid p(S)\text{ is collinear for every }S\in\mathcal S\}
\]
is polynomial in $q$, except possibly when $|I|=7$ and $\mathcal S$ is a Fano triple system.
\end{lemma}
\begin{proof}
Let $B$ be the incidence graph with point part $I$ and line neighborhoods $\mathcal S$. A collinear image $p(S)$ lies on a unique line unless all three images coincide, in which case it lies on $q+1$ lines. Thus
\begin{equation}\label{eq:collinearity}
 \ind_{p(S)\text{ collinear}}=
 \sum_{\mu\in\mathcal L_q}\ind_{p(S)\subseteq\mu}
 -q\ind_{|p(S)|=1}.
\end{equation}
For $\mathcal T\subseteq\mathcal S$, obtain $B_{\mathcal T}$ from $B$ by deleting the line vertices in $\mathcal T$ and identifying the three point vertices of every $S\in\mathcal T$. Expanding \eqref{eq:collinearity} over $\mathcal S$ gives the inclusion--exclusion formula
\[
 Z_{\mathcal S}(q)
 =H_B(q)+\sum_{\varnothing\ne\mathcal T\subseteq\mathcal S}
             (-q)^{|\mathcal T|}H_{B_{\mathcal T}}(q).
\]
Every nonempty $\mathcal T$ identifies at least three point vertices, so
\[
 |L(B_{\mathcal T})|\le |I|-2\le5.
\]
Lemma~\ref{lem:small}(1) makes all terms in the sum polynomial.

It remains to consider $H_B(q)$. By the proof of Lemma~\ref{lem:small}, a nonpolynomial contribution requires a reduction to $F$. Since
\[
 |L(B)|\le7=|L(F)|,
\]
such a reduction must preserve all seven point vertices. Line neighborhoods can then only grow by taking unions, so no line vertex can be deleted: all have degree at least three. If two line vertices are first identified, their neighborhoods are distinct triples $S_1,S_2$, giving
\[
 |S_1\cup S_2|\ge4>3=\deg_F(r)
 \qquad(r\in R(F)).
\]
No later step can shrink this neighborhood. Thus the reduction can reach $F$ only when $B\cong F$ initially, or equivalently when $|I|=7$ and $\mathcal S$ is a Fano triple system.
\end{proof}

For any map $p:I\to\PP^2(\F_q)$ and any subset $A\subseteq I$ with at least three elements, $p(A)$ is collinear exactly when $p(S)$ is collinear for every triple $S\subseteq A$. If $|A|\ge4$, two of these triples share a pair, so a family containing them cannot be a Fano triple system.

For a graph $G=(V,E)$ on $\ell$ vertices, write $F_k^G(q)$ for the number
of vector colorings in $\F_q^k$. Let $c_r^G(q)$ count the codimension-$r$
subspaces $K\subseteq\F_q^V$ such that
\begin{equation}\label{eq:kernel}
 K\cap\F_q^D=\{0\}\qquad\text{for each clique }D,
\end{equation}
where $\F_q^D$ consists of vectors whose coordinates outside $D$ are zero. We call
these subspaces \emph{admissible kernels}. Equivalently, $K^\perp$ is
contained in no hyperplane of $\A_G^q$. By
\cite[Proposition~6]{NianTsujieUchiumiYoshinaga},
\begin{equation}\label{eq:kernelsum}
 \chi(\A_G^q,T)=\sum_{r=0}^\ell c_r^G(q)\prod_{i=0}^{r-1}(T-q^i).
\end{equation}
The products $\prod_{i=0}^{r-1}(T-Q^i)$ are monic of successive degrees,
so the change of basis to the monomials and its inverse have entries
in $\Z[Q]$. Thus $G$ satisfies polynomiality exactly when each
$c_r^G(q)$ is polynomial in $q$.

\begin{lemma}\label{lem:integer}
If a rational function $f\in\Q(Q)$ takes integer values at all
sufficiently large prime powers, then $f\in\Q[Q]$.
\end{lemma}
\begin{proof}
Write $f=g+a/b$ with $g,a,b\in\Q[Q]$ and $\deg a<\deg b$. Choose
a positive integer $h$ with $hg\in\Z[Q]$. At every sufficiently
large prime power $q$, the value $ha(q)/b(q)=hf(q)-hg(q)$ is an
integer. It tends to zero as $q$ increases, so $a(q)=0$ for all
sufficiently large prime powers. Hence $a=0$.
\end{proof}

\begin{corollary}\label{cor:fixed-k}
Let $G$ be a graph on $\ell$ vertices. If $F_k^G(q)$ is polynomial in
$q$ for each $1\le k\le\ell$, then $G$ satisfies polynomiality.
\end{corollary}
\begin{proof}
For $\ell=0$, the characteristic polynomial is $1$. For $\ell\ge1$,
$c_0^G(q)=0$ by the singleton clique conditions. Evaluating
\eqref{eq:kernelsum} at $T=q^r$ for $1\le r\le\ell$ gives triangular
identities. Their left-hand sides
are the counts $F_r^G(q)$ by \eqref{eq:ff}, and the coefficient of
$c_r^G(q)$ is $|\GL_r(\F_q)|$. Successive substitution expresses
each $c_r^G(q)$ as a rational function of $q$. Since these coefficients
count subspaces, Lemma~\ref{lem:integer} shows that they are polynomials.
\end{proof}

For $t\ge0$, put $(x)_{\underline t}=\prod_{i=0}^{t-1}(x-i)$.
The Gaussian binomial coefficient $\gauss{k}{r}$ counts the
$r$-dimensional subspaces of $\F_q^k$ and is polynomial in $q$
for fixed $k,r$.

\section{Counterexamples from the Fano plane}\label{sec:fano}

We next express projective vector colorings as incidence counts. We aim to construct a graph for which the only nonpolynomial contribution is the Fano term $\Delta(q)$.

Let $G$ be $K_4$-free, and let $E^0\subseteq E$ consist of edges that belong to no triangle of $G$. In our constructions, $E^0$ will be the set of connecting edges. Put $E'=E\setminus E^0$. For $S\subseteq\Tri(G)$ and $J\subseteq E^0$, define
\[
 L_{G,S,J}(q)=
 \#\left\{p:[\ell]\to\PP^2(\F_q)\;\middle|\;
 \begin{array}{l}
 p(\tau)\text{ is collinear for every }\tau\in S,\\
 p(u)=p(v)\text{ for every }(u,v)\in J,\\
 p(u)\ne p(v)\text{ for every }(u,v)\in E'
 \end{array}
 \right\}.
\]
Applying inclusion--exclusion to collinear triangles and to equalities along the connecting edges gives
\begin{equation}\label{eq:triangle-ie}
 N_G(q)=\sum_{S\subseteq\Tri(G)}\sum_{J\subseteq E^0}
 (-1)^{|S|+|J|}L_{G,S,J}(q).
\end{equation}
This form will allow us to isolate the Fano contribution at the pair $(S,J)$ consisting of all generating triangles and all connecting edges.

Let $B_S$ be the bipartite graph with point part $[\ell]$ and line part $S$, with $v$ adjacent to $\tau$ exactly when $v\in\tau$. Every triangle edge lies in $E'$, so a map counted by $L_{G,S,J}(q)$ sends the vertices of each $\tau\in S$ to three distinct collinear points. These points determine a unique line. We may therefore introduce one line variable per selected triangle without changing the count.

For $A\subseteq E$, write $B_S/A$ for the graph obtained by identifying the point vertices in each connected component of $([\ell],A)$. For each fixed $(S,J)$, inclusion--exclusion on the remaining edge inequalities gives
\begin{equation}\label{eq:edge-ie}
 L_{G,S,J}(q)=\sum_{K\subseteq E'}(-1)^{|K|}H_{B_S/(J\cup K)}(q).
\end{equation}

We can also use fewer line vertices in \eqref{eq:edge-ie}. Join two
triangles of $S$ whenever they share an edge. The endpoints of that edge
have distinct images, so the two triangles determine the same line.
We can therefore use one line vertex for each connected component,
adjacent to all the vertices of its triangles. With this choice of
$B_S$, the same inclusion--exclusion gives \eqref{eq:edge-ie}.
The argument works in any projective space, where two distinct points
also determine a unique line.

In the two constructions below, each point of the Fano plane is
replaced by one vertex for each block of a partition of its three
incident lines. Each Fano line gives a generating triangle on the
three vertices for its blocks at the corresponding points. Connecting
edges form a tree on the vertices over each Fano point. A point is
\emph{unsplit} if it is represented by a single vertex. A triangle
other than a generating triangle is called an \emph{additional triangle}.

\begin{proposition}\label{prop:fano-orders}
Every $K_4$-free graph obtained by this construction has at least $11$
vertices. If the construction gives no additional triangles, it has
at least $13$ vertices.
\end{proposition}
\begin{proof}
With at most $10$ vertices, at least four Fano points are unsplit.
Any four of them form a $K_4$ because any two are adjacent through their common line.

Suppose there are at most $12$ vertices and no additional triangles.
There are at least two unsplit points. Any three unsplit points must
be collinear to avoid an additional triangle. At each of the four
points off such a line, the three lines to these unsplit points must
use different vertices for the same reason. This would give at least
$15$ vertices.
Thus exactly two points $x,y$ are unsplit and every other point has
two vertices.

Let $z$ be the third point on $xy$. For $p$ off $xy$, the lines $px$
and $py$ use different vertices to avoid an additional triangle.
Label $p$ by $x$ or $y$ according to which of these lines shares a
vertex with $pz$. At $z$, the two lines other than $xy$ must share
the second vertex. If $zp$ used the vertex for $xy$, that vertex,
the vertex for $pz$ at $p$, and the unsplit point labeling $p$ would
form an additional triangle.

For each of $x,y,z$, the two lines other than $xy$ pair the four
points off $xy$, and every pair occurs once. Two points labeled $x$
cannot be paired through $z$ or $x$, since they would form an
additional triangle with $x$ or with the second vertex at $z$,
respectively. Hence they must be paired through $y$.
Likewise, two points labeled $y$ must be paired through $x$.
Each label occurs at most twice, so there are two points
of each label. Pairing the two points labeled $x$ through $y$ also
pairs the other two points through $y$, a contradiction.
\end{proof}

\subsection{A graph on thirteen vertices}

Define $G_{13}$ on $[13]$ by taking all edges of the triangles
\begin{equation}\label{eq:d13}
 \begin{split}
 \D_{13}=\{&(1,2,5),(1,3,7),(2,4,9),(1,10,11),\\
            &(2,8,12),(3,6,13),(6,8,10)\}
 \end{split}
\end{equation}
and the six connecting edges
\[
 E_{13}^0=\{(3,4),(5,6),(7,8),(9,10),(11,12),(12,13)\}.
\]
The graph has $27$ edges and its only triangles are those in
$\D_{13}$. In particular, it is $K_4$-free. Contracting the connecting edges identifies the vertices as follows and sends $\D_{13}$ to $\D_F$.

\begin{center}
\begin{tabular}{lccccccc}
\toprule
Fano point & $a$ & $b$ & $c$ & $d$ & $e$ & $f$ & $g$\\
\midrule
Vertices of $G_{13}$ & $1$ & $2$ & $3,4$ & $5,6$ & $7,8$ & $9,10$ & $11,12,13$\\
\bottomrule
\end{tabular}
\end{center}

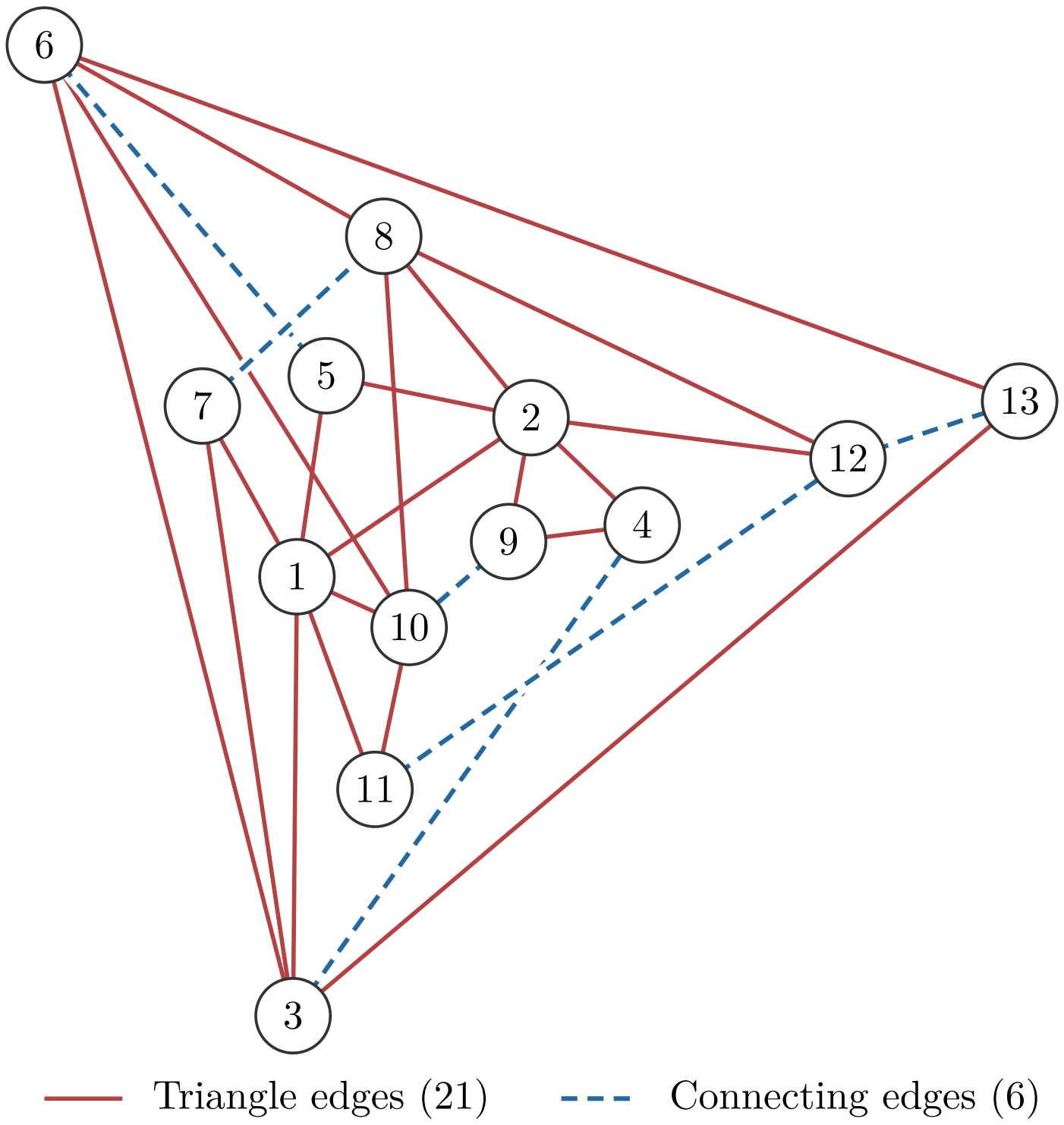
\begin{figure}[tbp]
\centering
\begin{tikzpicture}[x=0.85cm,y=0.85cm]
\coordinate (1)  at (2.59,4.50);
\coordinate (2)  at (4.99,6.13);
\coordinate (3)  at (2.55,0.00);
\coordinate (4)  at (6.13,5.03);
\coordinate (5)  at (2.89,6.56);
\coordinate (6)  at (0.00,9.95);
\coordinate (7)  at (1.62,6.25);
\coordinate (8)  at (3.48,7.99);
\coordinate (9)  at (4.76,4.86);
\coordinate (10) at (3.74,3.98);
\coordinate (11) at (3.39,2.32);
\coordinate (12) at (8.24,5.71);
\coordinate (13) at (10.00,6.30);
\foreach \a/\b/\c in {1/2/5,1/3/7,2/4/9,1/10/11,2/8/12,3/6/13,6/8/10}{
 \draw[triangle edge] (\a)--(\b)--(\c)--cycle;
}
\foreach \a/\b in {3/4,5/6,7/8,9/10,11/12,12/13}{
 \draw[connecting edge] (\a)--(\b);
}
\foreach \v in {1,...,13}{\node[graph vertex] at (\v) {\v};}
\draw[triangle edge] (0,-0.85)--(0.8,-0.85);
\node[anchor=west,font=\small] at (0.95,-0.85) {Triangle edges (21)};
\draw[connecting edge] (5.3,-0.85)--(6.1,-0.85);
\node[anchor=west,font=\small] at (6.25,-0.85) {Connecting edges (6)};
\end{tikzpicture}
\caption{The graph $G_{13}$.}\label{fig:g13}
\end{figure}

\begin{theorem}\label{thm:13}
There is a polynomial $A_{13}\in\Z[Q]$ such that
\begin{equation}\label{eq:n13}
 N_{G_{13}}(q)=A_{13}(q)-\Delta(q)
\end{equation}
for every prime power $q$. In particular, $G_{13}$ does not satisfy polynomiality.
\end{theorem}
\begin{proof}
Use \eqref{eq:triangle-ie} with $E^0=E_{13}^0$. If $S\subsetneq\D_{13}$, every graph in \eqref{eq:edge-ie} has at most six line vertices. Thus $L_{G_{13},S,J}(q)$ is polynomial for every $J$, by Lemma~\ref{lem:small}(1).

Now take $S=\D_{13}$. Every edge of $E'$ belongs to a generating triangle. If $K\ne\varnothing$ in \eqref{eq:edge-ie}, an edge of $K$ identifies two neighbors of the corresponding line vertex, reducing its degree to at most two. Lemma~\ref{lem:rec} removes this line vertex, leaving incidence counts with at most six line vertices. Hence all such terms are polynomial, for every $J$.

It remains to consider $K=\varnothing$. Each connecting edge has an endpoint belonging to just one generating triangle and to no other connecting edge. In the order listed in $E_{13}^0$, these endpoints are $4,5,7,9,11,13$. If $J\subsetneq E_{13}^0$, choose an omitted connecting edge. Its specified endpoint remains unmerged and gives a degree-one point vertex of $B_S/J$. The adjacent line vertex has degree three, since even contracting all connecting edges leaves the three points of each triangle distinct. Delete the point vertex by \eqref{eq:deg1}, then its now degree-two line neighbor by \eqref{eq:deg2}. The remaining counts have at most six line vertices and are polynomials.

For $J=E_{13}^0$ and $K=\varnothing$, the vertex-identification table gives $B_S/J=F$. Therefore the only term of \eqref{eq:triangle-ie} containing $\Delta(q)$ is
\[
 L_{G_{13},\D_{13},E_{13}^0}(q)=\Delta(q)+R(q),
 \qquad R\in\Z[Q].
\]
Its sign is $(-1)^{7+6}=-1$, proving \eqref{eq:n13}.

Suppose that $P_{G_{13}}$ existed. By \eqref{eq:ff} and~\eqref{eq:n13}, the polynomial
\[
 P_{G_{13}}(Q,Q^3)-(Q-1)^{13}A_{13}(Q)
\]
would vanish at every odd prime power and hence vanish identically. At $Q=2$, however, its value would be $-168\ne0$, a contradiction.
\end{proof}

\subsection{A graph on eleven vertices}

The next construction uses fewer vertices, at the cost of introducing three additional triangles. We show that these triangles contribute only polynomial terms.

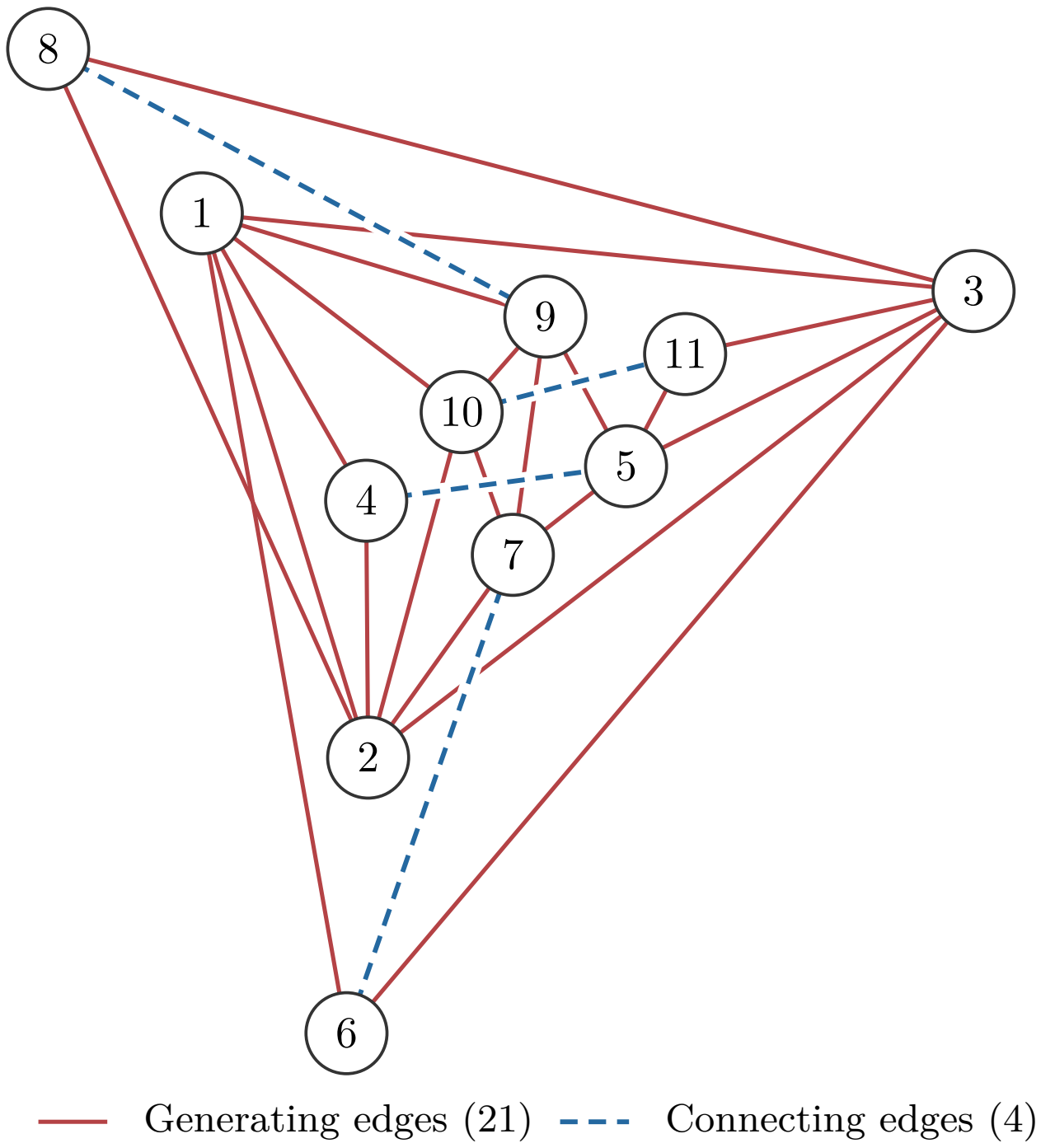
\begin{figure}[tbp]
\centering
\begin{tikzpicture}[
 x=0.79cm,y=0.79cm,
 tri/.style={triangle edge,line width=0.95pt},
 connector/.style={connecting edge,line width=1.1pt,
   preaction={draw=white,line width=3.3pt,solid}}
]
\coordinate (1)  at (1.56,8.33);
\coordinate (2)  at (3.25,2.80);
\coordinate (3)  at (9.40,7.54);
\coordinate (4)  at (3.23,5.41);
\coordinate (5)  at (5.87,5.76);
\coordinate (6)  at (3.03,0.00);
\coordinate (7)  at (4.72,4.86);
\coordinate (8)  at (0.00,10.00);
\coordinate (9)  at (5.05,7.28);
\coordinate (10) at (4.20,6.31);
\coordinate (11) at (6.47,6.90);
\foreach \a/\b/\c in {1/2/4,1/3/6,2/3/8,1/9/10,2/7/10,3/5/11,5/7/9}{
 \draw[tri] (\a)--(\b)--(\c)--cycle;
}
\foreach \a/\b in {4/5,6/7,8/9,10/11}{
 \draw[connector] (\a)--(\b);
}
\foreach \v in {1,...,11}{\node[graph vertex] at (\v) {\v};}
\draw[tri] (-0.1,-0.9)--(0.6,-0.9);
\node[anchor=west,font=\footnotesize] at (0.8,-0.9) {Generating edges (21)};
\draw[connector] (5.2,-0.9)--(5.9,-0.9);
\node[anchor=west,font=\footnotesize] at (6.1,-0.9) {Connecting edges (4)};
\end{tikzpicture}
\caption{The graph $G_{11}$.}\label{fig:g11}
\end{figure}

Define $G_{11}$ on $[11]$ by the edges of the generating triangles
\begin{equation}\label{eq:d11}
 \begin{split}
 \D_{11}=\{&(1,2,4),(1,3,6),(2,3,8),(1,9,10),\\
            &(2,7,10),(3,5,11),(5,7,9)\},
 \end{split}
\end{equation}
listed as $D_1,\ldots,D_7$, and the connecting edges
\[
 E_{11}^0=\{(4,5),(6,7),(8,9),(10,11)\}.
\]
Figure~\ref{fig:g11} shows the graph, which has $25$ edges. Besides the generating triangles, we have
\[
 U_1=(1,2,3),\qquad U_2=(1,2,10),\qquad U_3=(7,9,10).
\]
Edges shared by triangles are listed below. Edge $(1,2)$ is shared by $D_1$, $U_1$ and $U_2$.

\begin{center}
\begin{tabular}{ccc}
\toprule
Additional triangle & Generating triangles sharing an edge & Shared edges\\
\midrule
$U_1$ & $D_1,D_2,D_3$ & $(1,2),(1,3),(2,3)$\\
$U_2$ & $D_1,D_4,D_5$ & $(1,2),(1,10),(2,10)$\\
$U_3$ & $D_4,D_5,D_7$ & $(9,10),(7,10),(7,9)$\\
\bottomrule
\end{tabular}
\end{center}

In each pair of triangles sharing an edge, the third vertices are nonadjacent. Hence $G_{11}$ is $K_4$-free. Contracting the connecting edges again produces the Fano triple system, with the following vertex identifications.

\begin{center}
\begin{tabular}{lccccccc}
\toprule
Fano point & $a$ & $b$ & $c$ & $d$ & $e$ & $f$ & $g$\\
\midrule
Vertices of $G_{11}$ & $1$ & $2$ & $3$ & $4,5$ & $6,7$ & $8,9$ & $10,11$\\
\bottomrule
\end{tabular}
\end{center}

\begin{lemma}\label{lem:11merge}
If $S\subseteq\Tri(G_{11})$ contains at least one of $U_1,U_2,U_3$, then $L_{G_{11},S,J}(q)$ is polynomial in $q$ for every $J\subseteq E_{11}^0$.
\end{lemma}
\begin{proof}
Take $E^0=E_{11}^0$ and use \eqref{eq:edge-ie} with one line vertex
for each component of triangles joined by shared edges. We show that
there are at most five components.

Put $B=S\cap\{U_1,U_2,U_3\}$. Let $c(B)$ be the number of components among the triangles of $B$, and let $\Gamma(B)$ consist of the generating triangles sharing an edge with a member of $B$. A selected triangle in $\Gamma(B)$ joins a component meeting $B$; every other generating triangle contributes at most one further component. The number of components is therefore at most $c(B)+7-|\Gamma(B)|$. The possibilities are listed below.

\begin{center}
\begin{tabular}{lccc}
\toprule
$B$ & $c(B)$ & Triangles in $\Gamma(B)$ & Maximum number of components\\
\midrule
$\{U_1\}$ & 1 & $D_1,D_2,D_3$ & 5\\
$\{U_2\}$ & 1 & $D_1,D_4,D_5$ & 5\\
$\{U_3\}$ & 1 & $D_4,D_5,D_7$ & 5\\
$\{U_1,U_2\}$ & 1 & $D_1,D_2,D_3,D_4,D_5$ & 3\\
$\{U_1,U_3\}$ & 2 & $D_1,D_2,D_3,D_4,D_5,D_7$ & 3\\
$\{U_2,U_3\}$ & 2 & $D_1,D_4,D_5,D_7$ & 5\\
$\{U_1,U_2,U_3\}$ & 2 & $D_1,D_2,D_3,D_4,D_5,D_7$ & 3\\
\bottomrule
\end{tabular}
\end{center}

Each incidence count in \eqref{eq:edge-ie} therefore has at most five
line vertices and is polynomial by Lemma~\ref{lem:small}(1).
\end{proof}

\begin{theorem}\label{thm:11}
There is a polynomial $A_{11}\in\Z[Q]$ such that
\begin{equation}\label{eq:n11}
 N_{G_{11}}(q)=A_{11}(q)-\Delta(q)
\end{equation}
for every prime power $q$. In particular, $G_{11}$ does not satisfy polynomiality.
\end{theorem}
\begin{proof}
Use \eqref{eq:triangle-ie} with $E^0=E_{11}^0$. Every term involving an additional triangle is polynomial for every $J$, by Lemma~\ref{lem:11merge}. If $S\subsetneq\D_{11}$, the incidence counts in \eqref{eq:edge-ie} have at most six line vertices and are polynomial by Lemma~\ref{lem:small}(1).

Now take $S=\D_{11}$. Every edge of $E'$ belongs to a generating triangle, so a nonempty $K$ in \eqref{eq:edge-ie} reduces some line vertex to degree at most two. Removing it gives polynomial counts, as in the proof of Theorem~\ref{thm:13}.

For $K=\varnothing$ and $J\subsetneq E_{11}^0$, an omitted connecting edge leaves its endpoint in $\{4,6,8,11\}$ unmerged. This endpoint belongs to just one generating triangle and to no other connecting edge. It therefore gives a degree-one point vertex of $B_S/J$. Its line neighbor has degree three, since the three vertices of each generating triangle remain distinct even after all connecting edges are contracted. Equations~\eqref{eq:deg1} and~\eqref{eq:deg2} reduce the count to graphs with at most six line vertices.

Finally, when $J=E_{11}^0$ and $K=\varnothing$, the vertex-identification table gives $B_S/J=F$. Thus the only term of \eqref{eq:triangle-ie} containing $\Delta(q)$ is $L_{G_{11},\D_{11},E_{11}^0}(q)$, with sign $(-1)^{7+4}=-1$. This proves \eqref{eq:n11}.

The same argument as in Theorem~\ref{thm:13}, using $T=Q^3$, rules out $P_{G_{11}}$.
\end{proof}

\section{Nonpolynomiality of \texorpdfstring{$K_{3,3,3}$}{K333}}\label{sec:k333}

Other than the previous two examples, we show a counterexample with less number of vertices, later we shall show that it is a sharp lower bound of the number of vertices for a graph failing polynomiality.
\begin{theorem}\label{thm:main}
There is no polynomial $P(Q,T)\in\C[Q,T]$ such that
\[
 \chi(\A_{K_{3,3,3}}^q,T)=P(q,T)
\]
for every prime power $q$.
\end{theorem}

\begin{proof}
Suppose such a polynomial $P$ exists. Let $G=K_{3,3,3}$, with parts
$A=\{a_1,a_2,a_3\}$,
$B=\{b_1,b_2,b_3\}$, and $C=\{c_1,c_2,c_3\}$. Write
$N(q)=N_G^{(3)}(q)$. Let $M(q)$ count the projective vector colorings
in which $a_1,b_1,c_1$ have images $[1:0:0],[0:1:0],[0:0:1]$,
respectively. In every coloring counted by $N(q)$, the images of $a_1,b_1,c_1$
form an ordered independent triple. The projective linear group acts
transitively on these triples, so
\begin{equation}\label{eq:mod17-normalized}
 N(q)=b(q)M(q),\qquad
 b(q)=\frac{|\GL_3(\F_q)|}{(q-1)^3}=q^3(q+1)(q^2+q+1).
\end{equation}
Each remaining vertex forms a triangle with the two fixed vertices
in the other parts.
Its coordinate in the remaining direction is nonzero. There are
$q^2$ points with that coordinate nonzero, so $M(q)\le q^{12}$.

Put $S(Q)=P(Q,Q^3)$. By \eqref{eq:ff}, $S(q)$ is an integer
for every prime power $q$. Choose a $\Q$-basis $1,\alpha_1,\ldots,\alpha_s$
of the span of $1$ and the coefficients of $S$. Write
$S=S_0+\sum_{i=1}^s\alpha_i S_i$ with $S_i\in\Q[Q]$.
For $i\ge1$, linear independence gives $S_i(q)=0$ at every prime
power $q$, so $S_i=0$. Hence $S\in\Q[Q]$. By \eqref{eq:ff} and
\eqref{eq:mod17-normalized}, the rational function
\[
 H(Q)=\frac{S(Q)}{(Q-1)^9 b(Q)}
\]
takes the integer value $M(q)$ at every prime power $q$.
Lemma~\ref{lem:integer} shows that $H$ is a polynomial. The bound
$M(q)\le q^{12}$ gives $\deg H\le12$. We use the prime $17$ because
its primitive root $3$ gives $16$ distinct nonzero residues as powers
of $3$. Indeed, $3^8\equiv-1\pmod{17}$, so $3$ has order $16$.

Let $d$ be the least positive integer such that $F=dH\in\Z[Q]$.
Suppose $17$ divides $d$. Some coefficient of $F$ is nonzero
modulo $17$, since otherwise $(d/17)H$ would have integer
coefficients. Thus the reduction of $F$ in $\F_{17}[Q]$ is
nonzero and has degree at most $12$. For $1\le i\le13$,
\[
 F(3^i)=dM(3^i)\equiv0\pmod{17}.
\]
These $13$ powers give distinct roots, a contradiction. Hence
$17$ is coprime to $d$.

Since $2\equiv19\pmod{17}$ and $F$ has integer coefficients,
$F(2)\equiv F(19)\pmod{17}$. Cancelling $d$ gives
\begin{equation}\label{eq:mod17-congruence}
 M(2)\equiv M(19)\pmod{17}.
\end{equation}

We now count $M(q)$ by first counting all colorings and then dividing
by $b(q)$ in \eqref{eq:mod17-normalized}.

Put $\Pi=\mathbb P^2(\F_q)$ and $v=q^2+q+1$. Given the set $X$ of images
in $A$ and an image $b\in\Pi\setminus X$ in $B$, put
\[
 U_X(b)=\Pi\setminus\bigcup_{a\in X}\overline{ab},\qquad
 S_X(b)=\sum_{u,w\in\Pi\setminus X}
          |U_X(b)\cap U_X(u)\cap U_X(w)|^3.
\]
For fixed ordered images $b,u,w$ of $b_1,b_2,b_3$, each of the
three images in $C$ must lie outside every line joining an image
in $A$ to one in $B$. Thus each has the same set of choices, and
the three choices are independent. This gives the term in $S_X(b)$.

The images in $A$ are all equal, take exactly two values, are
distinct and collinear, or are independent. Write $C_1,C_2,C_3,C_4$
for the contributions to $N(q)$ in these four cases. In the first case,
choose their common point in $v$ ways. If the three images in $B$
lie on $d$ distinct lines through that point, there are
$(q+1)_{\underline d}\stirling{3}{d}$ maps from $B$ to the lines
through that point with exactly $d$ distinct images. On each line
there are $q$ choices other than
the common point in $A$, giving $q^3$ choices for the images in $B$.
Each image in $C$ has $q(q+1-d)$ choices. Hence
\begin{equation}\label{eq:mod17-equal}
 C_1=vq^3\sum_{d=1}^3
     (q+1)_{\underline d}\stirling{3}{d}\,[q(q+1-d)]^3,
\end{equation}
where $\stirling{3}{d}$ counts the partitions of the three vertices of $B$ into
$d$ nonempty classes.

For the other cases, use
\[
 \begin{gathered}
 P=[1:0:0],\qquad Q=[0:1:0],\qquad Z=[0:0:1],\\
 R=[1:1:0],\qquad E=[1:1:1].
 \end{gathered}
\]
When $q>2$, let $W$ be any point on $\overline{PQ}$ distinct from
$P,Q,R$. The rows below give $C_2,C_3,C_4$, respectively. Each contribution
is the product of the last two entries of its row.
\begin{center}
\begin{tabular}{cll}
\toprule
Representative $X$ & Choices for images in $A$ & Sum over images of $b_1$\\
\midrule
$\{P,Q\}$ & $3v(v-1)$
  & $(q-1)S_X(R)+q^2S_X(Z)$\\
$\{P,Q,R\}$ & $v(v-1)(q-1)$
  & $(q-2)S_X(W)+q^2S_X(Z)$\\
$\{P,Q,Z\}$ & $v(v-1)q^2$
  & $3(q-1)S_X(R)+(q-1)^2S_X(E)$\\
\bottomrule
\end{tabular}
\end{center}
In the first row, the factor $3$ chooses the position of the
singleton image. In the other rows, after choosing the first two
images, the third is respectively on or off their joining line.
The projective linear group is transitive on each type of pair or
triple in the table, so we use one representative $X$ for each type.

In the first two rows, all points on $\overline{PQ}$ outside $X$
give the same $U_X(b_1)$, and the points off the line form one orbit
under projective transformations fixing the line pointwise.
For $q=2$, omit the term involving $W$. In the third row, coordinate
permutations and rescalings give the representatives $R$ and $E$
for the $3(q-1)$ points with two nonzero coordinates and the
$(q-1)^2$ points with three, respectively.

By \eqref{eq:mod17-normalized},
\begin{equation}\label{eq:mod17-sum}
 M(q)=\frac{C_1+C_2+C_3+C_4}{b(q)}.
\end{equation}
We evaluate these sums by computer and obtain
\[
 M(2)=289,\qquad M(19)=819\,724\,147\,662\,727.
\]
Reducing modulo $17$ gives
\begin{equation}\label{eq:mod17-residues}
 M(2)\equiv0\pmod{17},\qquad M(19)\equiv3\pmod{17}.
\end{equation}

These residues contradict \eqref{eq:mod17-congruence}.
\end{proof}

\section{A counterexample in characteristic two}\label{sec:char2}

We now fix the characteristic at two and show that the count depends
on whether the extension degree is even or odd. The required configuration is the M\"obius--Kantor configuration \cite{Coxeter1950}, with eight points and eight triples:
\begin{equation}\label{eq:mk}
 \begin{split}
 \D_M=\{&(1,2,3),(1,4,5),(5,6,7),(1,7,8),\\
        &(3,5,8),(2,6,8),(3,4,6),(2,4,7)\}.
 \end{split}
\end{equation}
Let $M$ be its incidence graph, which is $3$-regular.

\begin{proposition}\label{prop:mk}
There is a polynomial $B_M\in\Z[Q]$ such that
\begin{equation}\label{eq:mkweak}
 H_M(q)=B_M(q)+2q^3(q^3-1)(q^2-1)\ind_{2\mid k}
 \qquad(q=2^k,\ k\ge1).
\end{equation}
\end{proposition}
\begin{proof}
Set $q=2^k$. As in the Fano case, we separate the pairs counted by $H_M(q)$ according to whether both maps are injective. If at least one is noninjective, inclusion--exclusion on coincidences gives incidence counts with at most seven vertices in one part. These are polynomial in $q=2^k$ by Lemma~\ref{lem:small}(2), since $\Delta(q)=q^3(q^3-1)(q^2-1)$ for $q=2^k$. Their total gives the polynomial $B_M(q)$.

We next show that the injective pairs are precisely the strong realizations of $\D_M$. Each point occurs with six of the other seven points in \eqref{eq:mk}, so the pairs not covered by the triples form a matching. Suppose that an injective pair $(p,\lambda)$ has an extra collinear triple. Some pair in that triple belongs to a triple of $\D_M$, whose third point then gives a fourth point on the same line. Of the six pairs among these four points, at least four are covered by $\D_M$, since at most two belong to the missing matching. They cannot all belong to one triple. Thus two distinct line vertices have the same image, contradicting injectivity of $\lambda$. Conversely, a strong realization uniquely determines an injective line map.

For $q=2^k$, Glynn \cite[Theorem~4.5(ii)]{Glynn1988} counts the eight-point sets in $\PP^2(\F_q)$ that realize the M\"obius--Kantor configuration. Their number is
\[
 \frac{q^3(q^3-1)(q^2-1)}{24}\ind_{q\equiv1\pmod 3}.
\]
For each such point set, composing one strong realization onto it with the $48$ automorphisms of the configuration \cite{Coxeter1950} gives all strong realizations with that image. Since $2^k\equiv1\pmod 3$ exactly when $k$ is even, multiplying by $48$ gives the second term of \eqref{eq:mkweak}.
\end{proof}

\begin{figure}[tbp]
\centering
\begin{tikzpicture}[x=0.85cm,y=0.85cm]
\coordinate (1)  at (7.79,8.13);
\coordinate (2)  at (3.06,5.83);
\coordinate (3)  at (7.31,3.14);
\coordinate (4)  at (4.29,3.23);
\coordinate (5)  at (0.54,8.18);
\coordinate (6)  at (4.97,6.02);
\coordinate (7)  at (9.43,9.32);
\coordinate (8)  at (8.93,2.16);
\coordinate (9)  at (2.46,2.81);
\coordinate (10) at (6.27,6.42);
\coordinate (11) at (3.58,7.56);
\coordinate (12) at (6.44,4.40);
\coordinate (13) at (5.07,1.61);
\coordinate (14) at (0.72,1.13);
\foreach \a/\b/\c in {1/2/3,1/5/7,8/9/10,1/10/12,3/8/13,2/9/14,4/5/9,2/6/11}{
 \draw[triangle edge] (\a)--(\b)--(\c)--cycle;
}
\foreach \a/\b in {3/4,5/6,7/8,10/11,12/13,13/14}{
 \draw[connecting edge] (\a)--(\b);
}
\foreach \v in {1,...,14}{\node[graph vertex] at (\v) {\v};}
\draw[triangle edge] (0.5,0.22)--(1.3,0.22);
\node[anchor=west,font=\small] at (1.45,0.22) {Triangle edges (24)};
\draw[connecting edge] (5.6,0.22)--(6.4,0.22);
\node[anchor=west,font=\small] at (6.55,0.22) {Connecting edges (6)};
\end{tikzpicture}
\caption{The graph $G_{14}$.}\label{fig:g14}
\end{figure}
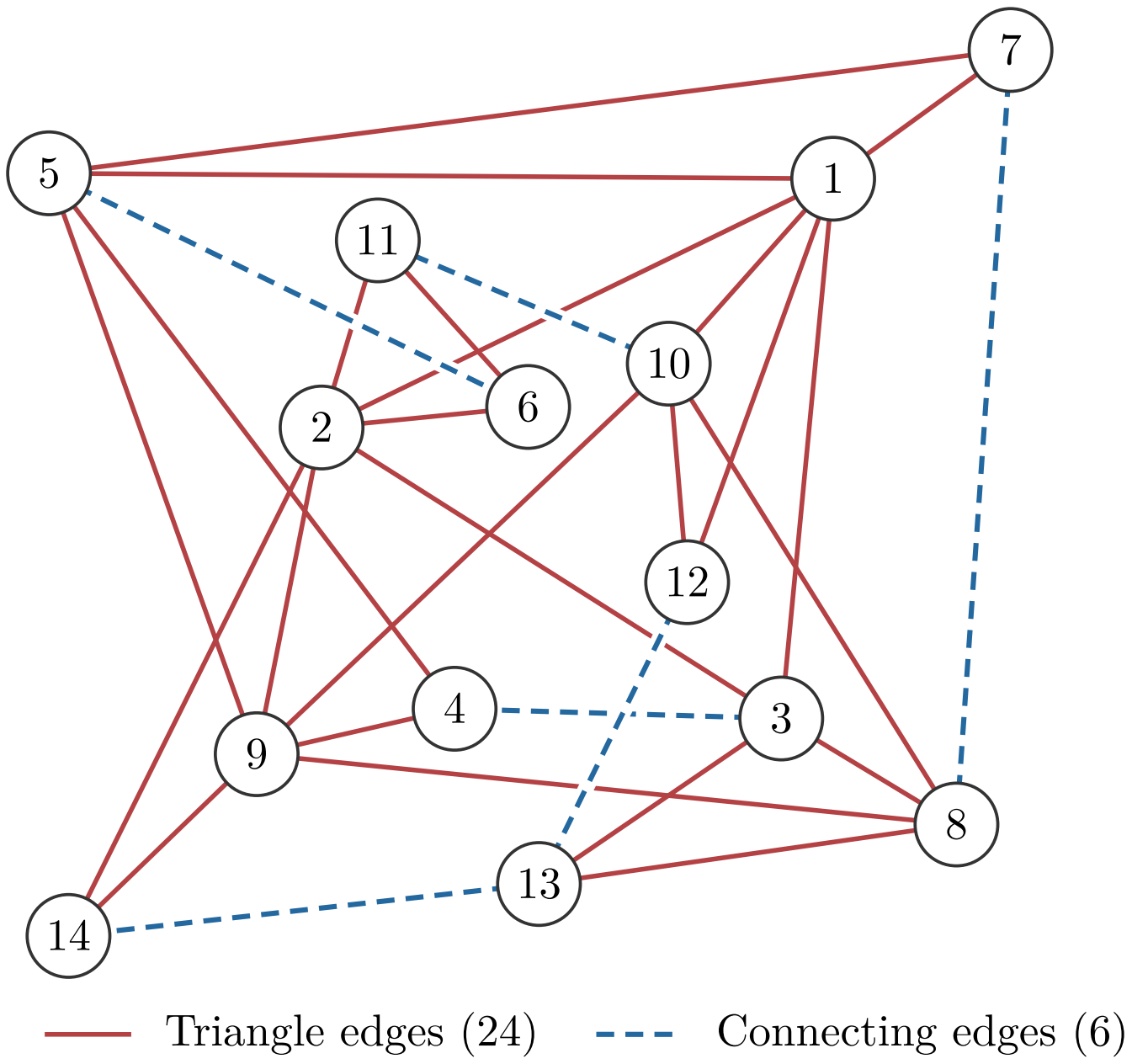

To obtain a graph counterexample, define $G_{14}$ on $[14]$ by the edges of
\begin{equation}\label{eq:d14}
 \begin{split}
 \D_{14}=\{&(1,2,3),(1,5,7),(8,9,10),(1,10,12),\\
            &(3,8,13),(2,9,14),(4,5,9),(2,6,11)\}
 \end{split}
\end{equation}
and the six connecting edges
\[
 E_{14}^0=\{(3,4),(5,6),(7,8),(10,11),(12,13),(13,14)\}.
\]
Figure~\ref{fig:g14} shows the graph. It has $30$ edges and exactly
the eight triangles in $\D_{14}$. These triangles are edge-disjoint,
so $G_{14}$ is $K_4$-free. Contracting the connecting edges gives the
M\"obius--Kantor triple system through the following identifications.

\begin{center}
\begin{tabular}{lcccccccc}
\toprule
M\"obius--Kantor point & $1$ & $2$ & $3$ & $4$ & $5$ & $6$ & $7$ & $8$\\
\midrule
Vertices of $G_{14}$ & $1$ & $2$ & $3,4$ & $5,6$ & $7,8$ & $9$ & $10,11$ & $12,13,14$\\
\bottomrule
\end{tabular}
\end{center}

\begin{theorem}\label{thm:fixed2}
There is a polynomial $A_{14}\in\Z[Q]$ such that
\begin{equation}\label{eq:n14}
 N_{G_{14}}(q)=A_{14}(q)+2q^3(q^3-1)(q^2-1)\ind_{2\mid k}
 \qquad(q=2^k,\ k\ge1).
\end{equation}
In particular, no $P(Q,T)\in\Q[Q,T]$ represents $\chi(\A_{G_{14}}^{2^k},T)$ for all $k\ge1$.
\end{theorem}
\begin{proof}
Use \eqref{eq:triangle-ie} with $E^0=E_{14}^0$. If $S\subsetneq\D_{14}$, every graph in \eqref{eq:edge-ie} has at most seven line vertices. Its incidence count is polynomial on the family $q=2^k$ by Lemma~\ref{lem:small}(2), since $\Delta(q)=q^3(q^3-1)(q^2-1)$ for $q=2^k$.

For $S=\D_{14}$, every edge of $E'$ belongs to a generating triangle. Thus each nonempty $K$ in \eqref{eq:edge-ie} gives a line vertex of degree at most two. Removing it leaves counts with at most seven line vertices, which are again polynomial on this family.

Suppose that $K=\varnothing$ and $J\subsetneq E_{14}^0$. Each connecting edge has an endpoint in $\{4,6,7,11,12,14\}$ belonging to just one generating triangle and to no other connecting edge. Choose an omitted edge. Its specified endpoint remains unmerged and has degree one in $B_S/J$. The adjacent line vertex has degree three, because even contracting all connecting edges leaves the three points of each triangle distinct. Equations~\eqref{eq:deg1} and~\eqref{eq:deg2} again reduce the count by one line vertex, giving polynomial counts on $q=2^k$.

For $J=E_{14}^0$ and $K=\varnothing$, the vertex-identification table gives $B_S/J=M$. Thus the only contribution not yet known to be polynomial comes from $(S,J)=(\D_{14},E_{14}^0)$, with sign $(-1)^{8+6}=1$. Proposition~\ref{prop:mk} gives \eqref{eq:n14}.

If $P$ existed, then
\[
 P(Q,Q^3)-(Q-1)^{14}A_{14}(Q)
\]
would vanish at $Q=2^k$ for every odd $k$, by \eqref{eq:ff} and~\eqref{eq:n14}. It would therefore vanish identically. For positive even $k$, however, its value at $Q=q=2^k$ would be $2q^3(q-1)^{14}(q^3-1)(q^2-1)\ne0$, a contradiction.
\end{proof}

This counterexample shows that we cannot even find a polynomial $P(Q,T)$ for the characteristic polynomial of a graph such that $P(2^k,T)=\chi(\mathcal{A}_G^{2^k},T)$ for all positive integers $k$.

\section{Polynomiality on at most eight vertices}\label{sec:eight}

In this section we prove polynomiality for graphs on at most eight
vertices. If $G$ has $\ell<8$ vertices, add $8-\ell$ isolated vertices to
obtain an eight-vertex graph $\widetilde G$. At $T=q^k$ each added
vertex contributes $q^k-1$ choices for its color. Since this holds
for every $k\ge1$, \eqref{eq:ff} gives
\[
 \chi(\A_{\widetilde G}^q,T)=(T-1)^{8-\ell}\chi(\A_G^q,T).
\]
If $\widetilde G$ satisfies polynomiality, divide
$P_{\widetilde G}(Q,T)$ by the monic polynomial $(T-1)^{8-\ell}$
in $\Q[Q][T]$. At every prime power $Q=q$, the displayed identity
makes the remainder zero. Its coefficients are polynomials in $Q$,
so the remainder vanishes identically. The quotient represents
$\chi(\A_G^q,T)$ at every prime power $q$. Thus it is enough to
prove the result for graphs on eight vertices.

Triangle-free graphs satisfy polynomiality by
\cite[Theorem~23]{NianTsujieUchiumiYoshinaga}.

\begin{theorem}\label{thm:omega3}
Every graph on eight vertices with clique number three
satisfies polynomiality.
\end{theorem}
\begin{proof}
Fix $k\ge3$ and apply \eqref{eq:triangle-ie} in $\PP^{k-1}(\F_q)$ with
$E^0=\varnothing$. In the count $L_{G,S,\varnothing}(q)$, each triangle
in $S$ is mapped to three distinct points on a line. As explained in
Section~\ref{sec:fano}, two triangles that share an edge are mapped
to the same line. Starting with one line vertex for each triangle
in $S$, identify the line vertices whenever their triangles share an
edge. We use the resulting line vertices in \eqref{eq:edge-ie}.

Choose one triangle for each remaining line vertex. These triangles
are pairwise edge-disjoint. By Tur\'an's theorem,
$G$ has at most $21$ edges, with equality only for $K_{3,3,2}$.
Seven edge-disjoint triangles would use all $21$ edges and give
even degree at every vertex, but $K_{3,3,2}$ has vertices of degree
five. Thus there are at most six remaining line vertices.

Each incidence graph in \eqref{eq:edge-ie} therefore has at most eight
point vertices and at most six line vertices. For $k=3$,
Lemma~\ref{lem:small}(1) shows that each incidence count is polynomial in
$q$. For $k>3$, we prove the same for all incidence graphs with these
bounds by induction on the number of vertices. The empty graph
has count one. The deletion factors for point vertices of degrees
zero and one are $(q^k-1)/(q-1)$ and $q+1$. For line vertices they
are $\gauss{k}{2}$ and $a_k=(q^{k-1}-1)/(q-1)$. For a line vertex
of degree two, the reduction \eqref{eq:deg2} holds with $q$ replaced
by $a_k-1$, since there are $a_k$ lines through a point. All these
factors are polynomials. We may therefore assume that every point
vertex has degree at least two and every line vertex has degree at
least three.

Let $L$ and $R$ be the point and line parts of an incidence graph,
with maps $p$ and $\lambda$ as in Section~\ref{sec:incidence}.
To count pairs $(p,\lambda)$ for which at least one map is not
injective, we apply inclusion--exclusion to equalities between
the images of two vertices in the same part. Each count in the sum
is for a graph obtained by identifying at least two such vertices.
That graph has fewer vertices, so its incidence count is polynomial
by induction.

When both maps are injective, let $X=p(L)$ be the set of point images
and let $\mathcal L=\lambda(R)$ be the set of line images.
Every point of $X$ lies on at least two lines in $\mathcal L$, and
each line in $\mathcal L$ contains at least three points of $X$.
If $x\in X$ lies outside a plane, each of two lines in $\mathcal L$
through $x$ contains another point of $X$ outside that plane, since
a line through $x$ meets the plane in at most one point. These two
other points are distinct. Thus any plane containing at least six
points of $X$ contains all of $X$.

If a line in $\mathcal L$ contains at least four points of $X$, it
spans such a plane with another line in $\mathcal L$ through one of
those points. It remains to consider the case in which each line in
$\mathcal L$ contains exactly three points of $X$. Two lines in
$\mathcal L$ through a point of $X$ span a plane $H$ containing at
least five points of $X$. If there are points of $X$ outside $H$,
there are exactly three, say $x,y,z$. The two lines in $\mathcal L$
through $x$ must be $xy$ and $xz$, so $x,y,z$ are noncollinear.
The same argument at $y$ shows that $yz$ is also in $\mathcal L$.
Each of these three lines contains a point of $X$ in $H$, and these
points are distinct since the lines meet pairwise outside $H$.
The plane through $x,y,z$ therefore contains at least six points of
$X$, so it contains all of $X$.

The points of $X$ span their plane, and every line in $\mathcal L$
lies in it. There are $\gauss{k}{3}$ choices for the plane. Within
the plane, we count pairs of injective maps $(p,\lambda)$ by
inclusion--exclusion on equal point or line images. Each incidence
count in the resulting sum has at most six line vertices and is
polynomial by Lemma~\ref{lem:small}(1).

Thus $N_G^{(k)}(q)$ and $F_k^G(q)$ are polynomial for every fixed
$k\ge3$. For $k=1,2$ they vanish. Apply Corollary~\ref{cor:fixed-k}.
\end{proof}

We next count the admissible kernels of dimension at most three
from Section~\ref{sec:incidence} to prove the case of clique number at least $5$.

\begin{theorem}\label{thm:highclique}
Let $G=(V,E)$ be a finite simple graph on $\ell$ vertices.
For each fixed $0\le d\le3$, the number of admissible kernels of
dimension $d$ is a polynomial in $q$ with rational coefficients.
Furthermore, if $\omega(G)\ge\ell-3$, then
$G$ satisfies polynomiality. In particular, every graph on eight vertices with
clique number at least five satisfies polynomiality.
\end{theorem}
\begin{proof}
Let $B$ be a $d\times\ell$ matrix whose rows form a basis of the
kernel. Projection onto the coordinates outside a clique $D$ is
injective on the row space exactly when the columns outside $D$
have rank $d$. Thus \eqref{eq:kernel} becomes
\begin{equation}\label{eq:complementrank}
 \rank B_{V\setminus D}=d\qquad\text{for each clique }D.
\end{equation}
For $d=0$, there is one such matrix. For $d=1$, the rank tests
depend only on the support of the row, and each admissible support
of size $s$ contributes $(q-1)^s$. For $d=2$, the rank tests depend
only on the support and the partition of its nonzero columns into classes
of proportional columns. If an admissible pattern has support of
size $s$ and $t$ classes, the count is $(q-1)^s(q+1)_{\underline t}$,
since there are $q+1$ points in $\PP^1(\F_q)$.

Let $d=3$ and let $I$ index the nonzero columns of $B$. If a clique
$C$ of $G[I]$ leaves at most two nonzero columns outside $C$, then
those columns have rank at most two, so this support contributes zero.
For each remaining support, choose two nonadjacent vertices $a,b\in I$.
Projectivizing the nonzero columns gives a map $p:I\to\PP^2(\F_q)$.
Since every clique of $G$ meets $I$ in a subset of a maximal clique
of $G[I]$, \eqref{eq:complementrank} is equivalent to require
$p(I\setminus C)$ to be noncollinear for each maximal clique $C$ of $G[I]$.

By inclusion--exclusion, it is enough to count maps for which $p(S)$
is collinear for each selected complement $S=I\setminus C$. Form a
bipartite graph with point part $I$ and a line vertex for each
selected $S$, adjacent to the point vertices in $S$. Expanding
\eqref{eq:collinearity} gives incidence counts in which some line
vertices are deleted and the point vertices in their neighborhoods
are identified, with a factor of $-q$ for each deleted line vertex.
Every complement contains $a$ or $b$, so each remaining line vertex
has a neighbor representing $a$ or $b$.

We show that these incidence counts are polynomial by induction on
the number of vertices. If there are no line vertices, each point
image can be chosen freely. If the graph has a $4$-cycle, apply
Lemma~\ref{lem:rec}. Identifying vertices preserves the condition
that each line vertex has a neighbor representing $a$ or $b$.
If the graph has no $4$-cycle, any other point vertex shares at most
one line neighbor with each point vertex representing $a$ or $b$.
It therefore has degree at most two and can be deleted using
Lemma~\ref{lem:rec}. If only the point vertices representing $a$
or $b$ remain, every line vertex has degree at most two, so we can
delete a line vertex instead. These reductions preserve the same
adjacency condition and express the count in terms of smaller graphs
with polynomial coefficients.

The rank conditions ensure that $B$ has full row rank. Each
projective map has $(q-1)^{|I|}$ lifts to matrices with
nonzero columns indexed by $I$. Summing over $I$ gives the number
of matrices $B$ for $d=3$.

Dividing the matrix count by $|\GL_d(\F_q)|$ gives a rational function
whose values count kernels. Lemma~\ref{lem:integer} gives polynomiality.

In \eqref{eq:kernelsum}, $c_r^G(q)=0$ for $r<\omega(G)$ because the
quotient by an admissible kernel must be injective on the coordinate
subspace of a maximum clique. If $\omega(G)\ge\ell-3$, every remaining
$c_r^G(q)$ counts kernels of dimension $\ell-r\le3$ and is polynomial
by the first part, so $G$ satisfies polynomiality.
\end{proof}

For clique number four, we count colorings by deleting a vertex of
degree at most five and then extending the coloring to that vertex.
For a vector coloring $c$ and a set $U$ of vertices, let $M$ be the
collection of subsets $S\subseteq U$ for which $(c(v))_{v\in S}$ is
linearly independent.

\begin{proposition}\label{prop:boundary}
Let $H$ be a graph on seven vertices, let $U\subseteq V(H)$ with
$|U|\le5$, and fix a collection $M$ of subsets of $U$.
Let $B_{H,U,M}(q)$ count the vector colorings of $H$ in $\F_q^4$
whose independent subsets of $U$ are exactly those in $M$.
Then $B_{H,U,M}(q)$ is polynomial in $q$.
\end{proposition}
\begin{proof}
For each $1\le r\le4$, count colorings spanning a fixed
$r$-dimensional subspace of $\F_q^4$. We then multiply by
$\gauss{4}{r}$ and sum over $r$. A collection $M$ that omits the
empty set or a singleton in $U$ gives zero. For each $r$, the count
is also zero if $M$ contains a set of size greater than $r$.
For $r\le2$, the partition into
classes with equal projective images determines which subsets are
independent, so it determines whether the clique conditions and
the requirements on $U$ hold. Each allowed partition into $t$
classes contributes $((q^r-1)/(q-1))_{\underline t}(q-1)^7$.
For $r=2$, only partitions with $t\ge2$ span the subspace.

Suppose $r=3$. A $K_4$ in $H$ makes the count zero, so assume that $H$
is $K_4$-free. Projectivize the seven nonzero columns. A pair in $U$
is independent exactly when its images are distinct, and a triple
is independent exactly when its images are noncollinear. The graph
requires distinct images on edges and noncollinear images on triangles.
The seven images must also span the plane.

Apply inclusion--exclusion to requirements of distinct images and
noncollinearity. A term that identifies points leaves at most six
point vertices. By Lemma~\ref{lem:seven-collinear} and the observation
following it, the only possible exception is a term with exactly
the seven triples of a Fano triple system. Any triple required by
the conditions on $U$ is contained in $U$.

Choose distinct $a,b\in V(H)\setminus U$. Every Fano triple meeting
$\{a,b\}$ must be a triangle of $H$. Since every pair lies in a
Fano triple, both $a$ and $b$ are adjacent in $H$ to all six other
vertices. A Fano line through $a$ but not $b$ has the form $\{a,x,y\}$
with $x,y\notin\{a,b\}$, and forces the edge $xy$. Thus
$\{a,b,x,y\}$ is a $K_4$, a contradiction. The projective count is therefore polynomial. Each projective
coloring contributes $(q-1)^7$ vector colorings.

Now suppose $r=4$. We may assume $\omega(H)\le4$. Write a full-rank
coloring as a $4\times7$ matrix $A$, and represent its kernel by the
row space of a full-rank $3\times7$ matrix $B$. Projection of
$\ker A$ onto the coordinates outside $S$ has kernel
$\ker A\cap\F_q^S$ of dimension $|S|-\rank A_S$. Its image
has dimension $\rank B_{V(H)\setminus S}$, so
\begin{equation}\label{eq:duality}
 \rank A_S=|S|-3+\rank B_{V(H)\setminus S}.
\end{equation}
For $S\subseteq U$ with $|S|\le4$, the complementary columns of
$B$ must have rank three if $S\in M$ and rank at most two otherwise.
The same test requires rank three for the complement of each clique.

Fix the set of nonzero columns of $B$. A complement with at most
two nonzero columns always has rank at most two. If it needs rank
three, the count is zero. On the remaining complements, rank at
most two means that the projective images are collinear. Apply
inclusion--exclusion to the noncollinearity conditions, including
the requirement that $B$ have full row rank.
By Lemma~\ref{lem:seven-collinear}, a possible exception requires
seven nonzero columns and a Fano triple system. The only triples
from the conditions on $U$ are complements of four-element subsets
of $U$. They all contain $R=V(H)\setminus U$, where $|R|\ge2$.
At most one such triple can occur in a Fano family, since distinct
Fano lines meet in just one point.

Consequently at least six of its seven triples must be complements
of four-vertex cliques of $H$. Each pair of the seven vertices is disjoint from exactly two Fano
triples, since three Fano triples pass through each vertex and one
contains both. Thus the complements of any six Fano triples cover
every pair. This forces $H=K_7$, contrary to
$\omega(H)\le4$. This rules out the exceptional term.

Counting the nonzero vector representatives of each projective point
gives a polynomial count $D(q)$ of kernel bases.
By Lemma~\ref{lem:integer}, the quotient
\[
 \frac{D(q)}{|\GL_3(\F_q)|}
\]
is a polynomial counting the kernels that give the required
independent subsets.
Multiplying it by $|\GL_4(\F_q)|$ counts the full-rank matrices $A$.
Summing over the dimensions of the span proves the claim.
\end{proof}

We now count the choices for the vector at the deleted vertex from
the independent subsets of its neighbors.

\begin{lemma}\label{lem:extension}
Let $L$ be a graph on $\ell\le5$ vertices with $\omega(L)\le3$.
Let $(x_1,\ldots,x_\ell)$ be a vector coloring of $L$ in $\F_q^4$,
and let $M$ record the subsets of vertices with independent vectors.
The number of vectors $z\in\F_q^4$ such that $(z,x_i:i\in C)$ is
independent for every clique $C$ of $L$, including $C=\varnothing$,
is a polynomial $E_{L,M}(q)\in\Z[q]$ depending only on $L$ and $M$.
In particular, for a fixed $q$, all vector colorings of $L$ with the
same $M$ give the same number of choices for $z$.
\end{lemma}
\begin{proof}
For each maximal clique $C$ in $L$, the vector $z$ must lie outside
the subspace
\[
 U_C=\langle x_i:i\in C\rangle.
\]
It must also be nonzero. For $\ell=0$, the extension count is
$q^4-1$. Assume $\ell\ge1$ and let $r$ be the size of a largest
independent subset in $M$.

If $L$ has no edges, let $t$ be the number of proportionality
classes of the vectors $x_1,\ldots,x_\ell$. The independent pairs in $M$
determine $t$. The forbidden vectors are zero and the $t(q-1)$
nonzero vectors on those one-dimensional subspaces, giving
$q^4-1-t(q-1)$ choices for $z$. If $L$ has an edge and $r=2$,
the two vectors on that edge span the neighbor space, giving
$q^4-q^2$ extensions.

Let $r=3$. If $L$ has a triangle, its span is the whole neighbor
space, and the answer is $q^4-q^3$. Otherwise, let
$Y=\{[x_i]:i\in[\ell]\}$ be the set of projective images of the
vertices. The forbidden projective points are the points in $Y$
and those on the lines generated by the edges of $L$. They all
lie in one projective plane. Let $t$ be the number of distinct
edge lines. For each $p\in Y$, let $m_p$ be the number of these
lines containing $p$, and let $z_0$ be the number of points in $Y$
with $m_p=0$.

If three distinct edge lines meet at a point, that point belongs
to $Y$. Indeed, choose one edge for each line. Three edges on at
most five vertices cannot be pairwise disjoint, so two share a
vertex. Their distinct lines meet at the image of that vertex.
Thus each intersection outside $Y$ lies on exactly two edge lines.
The number of forbidden projective points is
\begin{equation}\label{eq:lineunion}
 t(q+1)-\binom t2+
 \sum_{p:m_p\ge1}\left(\binom{m_p}{2}-m_p+1\right)+z_0.
\end{equation}
The term $t(q+1)-\binom t2$ counts each point on $m\ge1$ lines
with weight $m-\binom m2$. For $m=1,2$ this weight is one, and
the sum over points in $Y$ with $m_p\ge1$ corrects the weight at the
remaining intersections. The term $z_0$ counts the points in $Y$ on none
of the lines. The independent subsets in $M$ determine $t,m_p,z_0$
through rank tests on at most four vertices. Multiplying \eqref{eq:lineunion} by
$q-1$ and adding one gives the number of forbidden vectors.

It remains to consider $r=4$, when $\ell=4$ or $5$.
For $\ell=4$, take the neighbor vectors as a coordinate basis.
Intersections of the $U_C$ are coordinate subspaces, so
inclusion--exclusion gives the result.

For $\ell=5$, there is one linear relation up to a nonzero scalar.
Its support $D\subseteq[5]$ is the unique minimal dependent subset,
so $M$ determines $D$. Rescale the vectors so the nonzero coefficients
in the relation are all one.
The neighbor space is then
\[
 V=\F_q^5/\langle h_D\rangle,\qquad
 h_D=\sum_{i\in D}e_i,
\]
with $x_i$ the images of the coordinate vectors.
For any $S\subseteq[5]$, the preimage of $U_S$ consists of vectors
$y=(y_i)$ satisfying
\begin{equation}\label{eq:equalzero}
 y_i=0\quad(i\notin S\cup D),\qquad
 y_i=y_j\quad(i,j\in D\setminus S).
\end{equation}
An intersection of such preimages is specified only by equality and
zero constraints. Its dimension is the number of equality classes of coordinates
that are free to vary, which is independent of the field. Each preimage contains
$\langle h_D\rangle$, so its image dimension is one less.
Inclusion--exclusion over the maximal cliques now gives
$E_{L,M}(q)\in\Z[q]$ in every characteristic.
\end{proof}

\begin{theorem}\label{thm:lowdegree}
Let $G$ be an eight-vertex graph with $\omega(G)=4$.
If $G$ has a vertex of degree at most five, then there is a polynomial
$P_G(Q,T)\in\Q[Q,T]$ with
\[
 \chi(\A_G^q,T)=P_G(q,T)
\]
for every prime power $q$.
\end{theorem}
\begin{proof}
Choose such a vertex $v$, and put $H=G-v$, $U=N_G(v)$ and $L=G[U]$.
Then $|U|\le5$ and $\omega(L)\le3$.
Group the vector colorings of $H$ in $\F_q^4$ by the collection $M$
of independent subsets of $U$. Every clique through $v$ is $\{v\}\cup C$ for a clique $C$
of $L$. Hence the number of four-dimensional vector colorings is
\begin{equation}\label{eq:local}
 F_4^G(q)=\sum_M B_{H,U,M}(q)E_{L,M}(q),
\end{equation}
where the sum runs over the collections $M$ that arise from a
four-dimensional coloring of $H$ for at least one field order.
This is a fixed finite set because $U$ is finite.
Proposition~\ref{prop:boundary} and Lemma~\ref{lem:extension} make
\eqref{eq:local} a polynomial in $q$.

Since $G$ contains a $K_4$, all its four-dimensional colorings have
rank four. Thus
\[
 c_4^G(q)=\frac{F_4^G(q)}{|\GL_4(\F_q)|}
\]
is polynomial by Lemma~\ref{lem:integer}.
The coefficients $c_r^G$ for $r<4$ vanish.
For $r>4$ the kernel dimension $8-r$ is at most three, so
Theorem~\ref{thm:highclique} applies.
Substitution into \eqref{eq:kernelsum} proves the theorem.
\end{proof}

Lemma~\ref{lem:extension} can fail when $L$ has six vertices, so
we treat graphs of minimum degree at least six separately.
Up to isomorphism, $K_{2,2,2,2}$ is the only eight-vertex graph with
clique number four and minimum degree at least six.

\begin{theorem}\label{thm:uniform-k2222}
The graph $K_{2,2,2,2}$ satisfies polynomiality.
\end{theorem}

We count the four-dimensional projective vector colorings according
to the span of the points in the first two parts. Write the four
parts as
\[
 A=\{a_1,a_2\},\quad B=\{b_1,b_2\},\quad
 C=\{c_1,c_2\},\quad D=\{d_1,d_2\}.
\]
A projective vector coloring is a map whose images on every transversal $(a_i,b_j,c_k,d_l)$
are independent. Values within a part may coincide.
We use the same labels for vertices and their images under the coloring.

In \eqref{eq:kernelsum}, the coefficients with $r<4$ vanish, and
Theorem~\ref{thm:highclique} gives polynomiality for the
coefficients with $r>4$.
Every valid four-dimensional coloring has rank four, so
\[
 c_4^{K_{2,2,2,2}}(q)
 =\frac{(q-1)^8N_{K_{2,2,2,2}}^{(4)}(q)}{|\GL_4(\F_q)|}.
\]
By Lemma~\ref{lem:integer}, polynomiality of
$N_{K_{2,2,2,2}}^{(4)}(q)$ gives polynomiality of the quotient.

First suppose the four images in $A$ and $B$ span the whole space.

\begin{proposition}\label{prop:rank4-u}
Fix four projectively independent points $a_1,a_2,b_1,b_2$ in
$\mathbb P^{3}(\F_q)$. The number $R(q)$ of ordered points $c_1,c_2,d_1,d_2$
such that every $(a_i,b_j,c_k,d_l)$ is independent is a polynomial in
$q$ with rational coefficients.
\end{proposition}
\begin{proof}
Take $a_1,b_1,a_2,b_2$ to be the four coordinate points in that order.
Use vector representatives of $c_1,d_1,c_2,d_2$ as the columns of a
$4\times4$ matrix $Z=(z_{ij})$. Expanding a transversal determinant
along its two coordinate columns leaves a $2\times2$ minor of $Z$.
The two rows are one from each of $A,B$, and the two columns are one
from each of $C,D$. In the chosen orders these are exactly the $16$
rectangles on rows $i,i+1$ and columns $j,j+1$, with indices taken
modulo $4$.

Fix the set $S$ of nonzero positions of $Z$. If both products in a
required minor are zero, discard $S$. Call the remaining sets $S$
valid. When exactly one product is nonzero, the minor is nonzero.
Let $\mathcal E(S)$ be the set of required rectangles with all four
positions in $S$. By inclusion--exclusion it is enough to count
the choices of nonzero entries in $S$ for which the minors in
a chosen set $J\subseteq\mathcal E(S)$ vanish.

Temporarily fill the positions outside $S$ with arbitrary nonzero
entries, and for each rectangle put
\[
 \rho_{ij}=\frac{z_{ij}z_{i+1,j+1}}{z_{i+1,j}z_{i,j+1}}.
\]
The product of the $\rho_{ij}$ in each row and in each column is $1$.
Conversely, given an array of nonzero ratios with these products,
choose the seven entries in the first row and first column of $Z$
freely. For $1\le i,j\le3$, use
\[
 z_{i+1,j+1}=\rho_{ij}\frac{z_{i+1,j}z_{i,j+1}}{z_{ij}}
\]
to find the remaining entries. The row and column products determine
the ratios in the last row and last column from the first nine.
Thus each ratio array comes from exactly $(q-1)^7$ matrices.

View $\rho_{ij}$ as an edge value in $K_{4,4}$, with edges directed
from row vertices to column vertices. The row and column products
are the flow conditions in the multiplicative group $\F_q^\times$.
Setting the ratios for $J$ equal to $1$ is equivalent to deleting
the corresponding edges. Let $c_J$ be the number of connected
components of the remaining graph, including isolated vertices.
Choose a spanning forest. The values on its complement can be
chosen freely, and those on the forest are then determined by
working from the leaves. The condition at the last vertex of each
component follows from the others, since each edge value occurs
with opposite powers at its two endpoints. This gives
$(q-1)^{16-|J|-8+c_J}$ ratio arrays
\cite[proof of Theorem~2.4]{Sokal2005}.

Each choice of entries in $S$ extends to $(q-1)^{16-|S|}$ matrices
by filling the positions outside $S$, and the equations for $J$
use only entries in $S$. Hence the number of choices of entries
in $S$ for which all the minors in $J$ vanish is
\[
 \frac{(q-1)^7(q-1)^{16-|J|-8+c_J}}{(q-1)^{16-|S|}}
 =(q-1)^{|S|-|J|+c_J-1}.
\]
The exponent is nonnegative since setting every entry in $S$ to $1$
gives a solution for every $q$, including $q>2$. Inclusion--exclusion
gives the number of vector matrices
\begin{equation}\label{eq:toric-u}
 V(q)=\sum_{S\text{ valid}}\ \sum_{J\subseteq\mathcal E(S)}
        (-1)^{|J|}(q-1)^{|S|-|J|+c_J-1}\in\Z[q].
\end{equation}
Every column is nonzero, since a zero column would make a required
minor vanish. Each of the four projective points has $q-1$ vector
representatives, so $R(q)=V(q)/(q-1)^4$. Its integer values give
polynomiality by Lemma~\ref{lem:integer}.
\end{proof}

Next suppose the four images in $A$ and $B$ are distinct and span
a plane. We use a count of nowhere-zero flows in this case.

For a finite graph $\Gamma=(V,E)$, orient its edges arbitrarily and let
$\varphi_\Gamma(q)$ be the number of nowhere-zero $\F_q$-flows.
Apply inclusion--exclusion to the conditions that edge values be nonzero. This gives
\begin{equation}\label{eq:flow-u}
 \varphi_\Gamma(q)=\sum_{F\subseteq E}(-1)^{|E|-|F|}
                         q^{|F|-|V|+c(V,F)}\in\Z[q].
\end{equation}
Here $c(V,F)$ includes isolated vertices. The exponent is the dimension
of the flow space, because an oriented incidence matrix has rank
$|V|-c(V,F)$ over every field. Put
\[
 t=q-1,\qquad M=q^2-3q+3,\qquad h=t^4+t,
 \qquad \Phi(q)=\varphi_{K_{4,4}}(q).
\]

\begin{proposition}\label{prop:rank3-u}
Suppose the four points $a_1,a_2,b_1,b_2$ are distinct and span
a projective plane $H$.
If the four points are in general position in $H$, the number of
admissible ordered $(c_1,c_2,d_1,d_2)$ is
\begin{equation}\label{eq:Fg-u}
 F_{\mathrm g}(q)=q^3\Phi(q)+4q^3t^2M^3+2q^6M^2.
\end{equation}
If three of the four points are collinear, that count is
\begin{equation}\label{eq:Fd-u}
 F_{\mathrm d}(q)=h^3+4q^3t^8+2q^6t^4.
\end{equation}
\end{proposition}
\begin{proof}
Write the ambient vector space as $W\oplus\F_q$, with $\mathbb P(W)=H$.
Each outside point has a unique representative $(x,1)$ with $x\in W$.
For each $i,j$, choose a nonzero form $\ell_{ij}\in W^*$ whose
kernel is $\langle a_i,b_j\rangle$.
For outside points $(x,1),(y,1)$, the required determinant condition is
$\ell_{ij}(y-x)\ne0$. For an inside point $[z:0]$ and an outside point,
it is $\ell_{ij}(z)\ne0$. The two parts $C,D$ cannot both have a point in $H$, since those
two points together with $a_i,b_j$ would all lie in $H$.
We may therefore count according to whether zero, one, or two of
the four points are in $H$.

In general position, any three of the four joining lines
$\overline{a_i b_j}$ contain two that meet at a shared endpoint.
The third line avoids that endpoint because no three of
$a_1,a_2,b_1,b_2$ are collinear. Thus the three lines have empty intersection. The three forms
have zero common kernel in $W$, so they are linearly independent. It follows that the four forms
have rank three and that their unique linear relation up to scaling
has all four coefficients nonzero. Rescaling each form by its
coefficient in this relation identifies their joint image with
\[
 L=\{(z_1,z_2,z_3,z_4)\in\F_q^4:z_1+z_2+z_3+z_4=0\}.
\]
Let $Z(q)$ count the vectors in $L$ with all coordinates nonzero.
There are $(q-1)^3$ choices for the first three coordinates.
Exactly $(q-1)(q-2)$ of these have sum zero and force the fourth
coordinate to be zero. Hence
\[
 Z(q)=(q-1)(q^2-3q+3)=tM.
\]
Thus there are $M$ allowed inside projective points.

If all four points are outside, orient the four edges between $C$ and
$D$ cyclically. Their differences in $L$ sum to zero, and each of the
four coordinates of each difference is nonzero. These $4\times4$
arrays have zero row and column sums, hence are exactly nowhere-zero
flows on $K_{4,4}$. Conversely they determine all four outside points
up to a common translation in $W$, giving $q^3\Phi(q)$ choices.
If exactly one point is in $H$, there are four choices for the
vertex and $M$ choices for its image. The other three outside points form a two-edge path; its
base point has $q^3$ choices and each edge difference has $Z(q)$ choices.
This gives $4Mq^3Z(q)^2$.
With two inside points, both belong to one part. There are two choices
of that part. Its two values are chosen independently in $M^2$ ways,
and the other part has $q^6$ choices. This proves~\eqref{eq:Fg-u}.

If three of the four points are collinear, two joining lines
coincide with their common line. The other two join the fourth
point to two distinct points on that line. The three distinct
joining lines therefore form a triangle. Their defining forms
are independent and identify $W$ with $\F_q^3$.
When all four points are outside $H$, the four values in each
coordinate form a proper coloring of the $4$-cycle. Since
$\chi_{C_4}(q)=t^4+t=h$, there are $h^3$ choices for the four points.
An allowed inside point has $t^2$ choices. With one inside point, the
two outside differences have $t^3$ choices each and the base has $q^3$
choices. With two inside points in the same part, their values have
$t^4$ choices and the other two points have $q^6$ choices.
These are the remaining terms of~\eqref{eq:Fd-u}.
\end{proof}

We now add the counts for the different choices of images in $A$ and $B$.

Write $v_3=q^2+q+1$, $v_4=q^3+q^2+q+1$, and
\[
 I(q)=v_4(v_4-1)=v_4qv_3.
\]
Let $H(q)=N_{K_{2,2,2}}^{(3)}(q)$. Since $6-\omega(K_{2,2,2})=3$,
Theorem~\ref{thm:highclique} gives polynomiality for $K_{2,2,2}$.
Equation~\eqref{eq:ff} then expresses $H(q)$ as a rational function of
$q$, and Lemma~\ref{lem:integer} gives polynomiality for $H(q)$.
Let $L(q)$ count projective vector colorings of $K_{2,2}$ on a
projective line. If the two images in the first part coincide,
there are $q+1$ choices for their common point and $q$ choices
for each image in the second part. If they are distinct, there
are $(q+1)q$ choices for the ordered pair and $q-1$ choices for
each image in the second part. Thus
\begin{equation}\label{eq:L-u}
 L(q)=(q+1)\bigl(q^2+q(q-1)^2\bigr).
\end{equation}
All pairs below are ordered, and their values within one part may coincide.

First count the colorings where the pair in part $A$ coincides.
Choose the common image in $v_4$ ways. In the quotient by its
one-dimensional subspace, the condition is that each triple of images,
one from each of $B,C,D$, be independent. Each point of the quotient plane has $q$ lifts, so the
contribution is $v_4q^6H(q)$. The same count holds when the images
in part $B$ coincide. If the two images coincide within each pair,
the two common images are distinct. Quotienting by their span
gives $L(q)$ choices for the remaining images and $q^2$ lifts per
point. Inclusion--exclusion therefore gives
\begin{equation}\label{eq:collapse-u}
 2v_4q^6H(q)-I(q)q^8L(q).
\end{equation}

Now assume the images within each of the parts $A,B$ are
distinct. Any two vertices in different parts occur together
in a transversal, so the four images are pairwise distinct. Fix the $A$-pair in
$I(q)$ ways, and let $\lambda=\overline{a_1a_2}$.
The dimensions below are vector-space dimensions of the four-point span.
\begin{enumerate}
\item Dimension two. Both $B$-values lie on $\lambda$ and avoid the
$A$-values, giving $(q-1)(q-2)$ choices. Each pair $a_i,b_j$ spans the same line $\lambda$, so quotienting
by its span gives $q^8L(q)$ choices for the remaining points.
\item Dimension three. There are $q+1$ planes through $\lambda$.
In a fixed plane, let $b=\overline{b_1b_2}$ and $s=b\cap\lambda$.
For general position, $s$ has $q-1$ choices, $b\ne\lambda$ has $q$
choices through $s$, and the ordered $B$-pair avoids $s$ in $q(q-1)$
ways. Multiplying by the $q+1$ choices of plane gives
$q^2(q+1)(q-1)^2$ choices.

For a collinear triple, either $s$ is an $A$-value and both $B$-values
avoid it, or $s$ is neither $A$-value and is one $B$-value.
In the first case choose $s$ in two ways, $b$ in $q$ ways, and
the ordered $B$-pair in $q(q-1)$ ways. In the second case choose
$s$ in $q-1$ ways, $b$ in $q$ ways, the position of $s$ in two
ways, and the other image in $q$ ways. With $q+1$ planes the total
is $4q^2(q^2-1)$. Their completion counts are those of
Proposition~\ref{prop:rank3-u}.
\item Dimension four. The first $B$-value is outside $\lambda$ in
$q^2(q+1)$ ways, and the second is outside the resulting plane in $q^3$
ways. Their completion count is $R(q)$ from
Proposition~\ref{prop:rank4-u}.
\end{enumerate}
Adding the contributions gives
\begin{equation}\label{eq:assembly-u}
\begin{aligned}
 N_{K_{2,2,2,2}}^{(4)}(q)
 ={}&2v_4q^6H(q)-I(q)q^8L(q)\\
 &+I(q)\bigl[(q-1)(q-2)q^8L(q)\\
 &\qquad+q^2(q+1)(q-1)^2F_{\mathrm g}(q)\\
 &\qquad+4q^2(q^2-1)F_{\mathrm d}(q)
             +q^5(q+1)R(q)\bigr].
\end{aligned}
\end{equation}
Every term on the right is polynomial in $q$. The reduction to
four-dimensional colorings above proves
Theorem~\ref{thm:uniform-k2222}.

\begin{theorem}\label{thm:eight-status}
Every finite simple graph on at most eight vertices satisfies polynomiality.
\end{theorem}
\begin{proof}
The reduction at the start of this section leaves the eight-vertex
case. The triangle-free case follows from
\cite[Theorem~23]{NianTsujieUchiumiYoshinaga}. Theorems~\ref{thm:omega3}
and~\ref{thm:highclique} cover clique number three and clique number
at least five, respectively. For clique number four,
Theorem~\ref{thm:lowdegree} covers graphs with a vertex of degree at most
five, and Theorem~\ref{thm:uniform-k2222} covers the remaining case.
\end{proof}

By Theorem~\ref{thm:eight-status}, we have that 9 is the sharp lower bound of number of vertices failing polynomiality.

\section{The conditional \texorpdfstring{$q\to1$}{q to 1} limit}\label{sec:limit}

Although polynomiality fails in general, we now show that under the assumption of polynomiality we can prove the limit in Conjecture~\ref{conj:ntuy}. We use the congruence
\begin{equation}\label{eq:congruence}
 N_G^{(k)}(q)\equiv\chi(G,k)\pmod{q-1},
\end{equation}
valid for every positive integer $k$ and every prime power $q$ by \cite[Theorem~14]{NianTsujieUchiumiYoshinaga} and~\eqref{eq:ff}.

\begin{theorem}\label{thm:limit}
If $G$ satisfies polynomiality, then \eqref{eq:conjlimit} holds for every $t\in\mathbb C$.
\end{theorem}
\begin{proof}
We first prove the required expansion for positive integers $t=k$. Put
\[
 F_k(Q)=P_G(Q,Q^k)-\chi(G,k)(Q-1)^\ell.
\]
By \eqref{eq:ff} and~\eqref{eq:congruence}, $F_k(q)$ is an integer multiple of $(q-1)^{\ell+1}$ at every prime power. We claim that this numerical divisibility implies divisibility of $F_k(Q)$ by $(Q-1)^{\ell+1}$ in $\Q[Q]$.

Choose a positive integer $D$ with $DF_k\in\Z[Q]$ and divide $DF_k(Q)$ by the monic polynomial $(Q-1)^{\ell+1}$. The remainder $r_k(Q)\in\Z[Q]$ has degree at most $\ell$, and $r_k(q)$ is divisible by $(q-1)^{\ell+1}$ at every prime power. For sufficiently large $q$, its absolute value is smaller than this divisor, so $r_k(q)=0$. Hence $r_k$ vanishes identically, proving the claim. We obtain
\begin{equation}\label{eq:integerexp}
 P_G(Q,Q^k)=\chi(G,k)(Q-1)^\ell+O\bigl((Q-1)^{\ell+1}\bigr).
\end{equation}

To pass from positive integers to arbitrary complex $t$, write $P_G(Q,T)=\sum_{a,b}p_{ab}Q^aT^b$ and set $Q=e^h$. Then
\[
 P_G(e^h,e^{th})=\sum_{j\ge0}A_j(t)h^j,\qquad
 A_j(t)=\frac1{j!}\sum_{a,b}p_{ab}(a+bt)^j.
\]
Each $A_j(t)$ is a polynomial in $t$. Since $e^h-1=h+O(h^2)$, equation~\eqref{eq:integerexp} gives $A_j(k)=0$ for $j<\ell$ and $A_\ell(k)=\chi(G,k)$ at every positive integer $k$. Polynomial identity then gives the same equalities for every complex $t$. Dividing by $(e^h-1)^\ell$ and letting $h\to0$ proves \eqref{eq:conjlimit}.
\end{proof}

\section{Concluding remarks}

The first two counterexamples attain two bounds for the Fano
construction in Section~\ref{sec:fano}. In $G_{13}$, the seven
generating triangles are the only triangles. Proposition~\ref{prop:fano-orders}
shows that this requires at least $13$ vertices. In $G_{11}$, the three
additional triangles can occur in the incidence expansion, and
Lemma~\ref{lem:11merge} shows that the associated terms are polynomial.
Allowing additional triangles thus brings the minimum order of the
construction down to $11$. With fewer vertices the construction
contains a $K_4$, so it has no three-dimensional projective vector
colorings and the evaluation at $T=q^3$ vanishes for every $q$.

For $K_{3,3,3}$, fixing one color in each part gives a bound of
$q^{12}$ on the normalized coloring count. Polynomiality would force a
congruence modulo $17$, which fails for the counts at $q=2$ and $q=19$.
Since every graph on at most eight vertices satisfies polynomiality,
$K_{3,3,3}$ is a counterexample with the fewest possible vertices.

In the M\"obius--Kantor example, the value at $T=q^3$ depends on
whether the extension degree is even or odd, even when the
characteristic is fixed at two. This raises the question of which
graphs admit finitely many polynomial formulas when the prime powers
are divided into suitable families.

We end with the following questions.
\begin{enumerate}
\item Can we characterize the graphs that satisfy polynomiality and
those that fail polynomiality?
\item For a fixed graph $G$ and prime $p$, does there always exist
an integer $m\ge1$ such that $\chi(\A_G^{p^k},T)$ is given by a
polynomial in $p^k$ and $T$ on each residue class of $k$ modulo $m$?
Can one obtain a more complicated dependence on $k$ by using
point--line configurations related to elliptic curves over
$\F_{p^k}$?
\end{enumerate}

\bibliographystyle{amsplain}
\bibliography{counterexample}
\end{document}